\documentclass[12pt,a4paper]{amsart}
\usepackage[margin=27mm]{geometry}
\usepackage[T1]{fontenc}
\usepackage{lmodern,amsmath,amssymb,amsthm,mathtools,mathrsfs,microtype}
\usepackage{xcolor}
\usepackage[colorlinks=true,linkcolor=blue!45!black,citecolor=blue!45!black,urlcolor=blue!55!black]{hyperref}
\newtheorem{theorem}{Theorem}[section]
\newtheorem{proposition}[theorem]{Proposition}
\newtheorem{lemma}[theorem]{Lemma}
\newtheorem{corollary}[theorem]{Corollary}
\theoremstyle{remark}
\newtheorem{remark}[theorem]{Remark}
\newcommand{\R}{\mathbb R}
\newcommand{\T}{\mathbb T}
\newcommand{\Sph}{\mathbb S}
\newcommand{\dd}{\,\mathrm d}
\newcommand{\diver}{\operatorname{div}}
\newcommand{\supp}{\operatorname{supp}}
\newcommand{\tr}{\operatorname{tr}}
\newcommand{\Hess}{\operatorname{Hess}}

\newcommand{\ip}[2]{\langle #1,#2\rangle}
\newcommand{\cF}{\mathcal F}
\newcommand{\cE}{\mathcal E}
\newcommand{\cT}{\mathcal T}
\newcommand{\eps}{\varepsilon}
\title[The weighted $p$-Laplace inverse problem]{On an inverse boundary value problem for the weighted $p$-Laplace equation}
\author[Qiu]{Dong Qiu}
\address{School of Mathematical Sciences, Zhejiang University}
\email{qiudong@zju.edu.cn}

  \author[X. Xu]{Xiang Xu}
  \address{School of Mathematical Sciences, and Center for Interdisciplinary Applied Mathematics, Zhejiang University, Hangzhou 310058, China}
\email{xxu@zju.edu.cn}
  
 \author[Y. Zhao]{Yue Zhao}
\address{School of Mathematics and Statistics, and Key Lab NAA-MOE, Central China Normal University,
Wuhan 430079, China}
\email{zhaoy@ccnu.edu.cn}

\author[Zhou]{Ting Zhou}
\address{
  School of Mathematical Sciences,
  Zhejiang University
}
\email{ting\_zhou@zju.edu.cn}
\begin{document}
\begin{abstract}
We prove that the Dirichlet-to-Neumann map determines a smooth positive weight in the weighted $p$-Laplace equation on a smooth bounded domain in dimensions $n\ge3$, for fixed $1<p<\infty$, $p\ne2$.
We also prove uniqueness from the second directional responses of the boundary energy at a single boundary value in all smooth directions, provided that the solution for one of the two weights has nonvanishing gradient on the closure of the domain.
\end{abstract}
\maketitle

\section{Introduction}
\label{sec:introduction}

Let $\Omega\subset\R^n$ be a bounded connected domain with smooth boundary, and let $\gamma\in C^\infty(\overline\Omega)$ be strictly positive.
%Here $C^\infty(\overline\Omega)$ denotes restrictions of smooth functions defined on a neighbourhood of the closure.
For fixed $1<p<\infty$, consider
\begin{equation}\label{eq:forward}
\begin{cases}
\diver\bigl(\gamma|\nabla u|^{p-2}\nabla u\bigr)=0 & \text{in }\Omega,\\
u=f & \text{on }\partial\Omega.
\end{cases}
\end{equation}
%All nonlinear solutions and boundary inputs are real valued.
Put $J(\xi)=|\xi|^{p-2}\xi$ for $\xi\ne0$ and $J(0)=0$. Write $\Phi(\xi)=|\xi|^p/p$ and $\mathcal X_p=W^{1,p}(\Omega)/W^{1,p}_0(\Omega)$.
The weak solution minimizes the strictly convex energy with the prescribed trace.
Its nonlinear Dirichlet-to-Neumann map $\Lambda_\gamma^p:\mathcal X_p\to\mathcal X_p^*$ is defined by
\begin{equation}\label{eq:DN}
\langle\Lambda_\gamma^p(f),h\rangle
=\int_\Omega\gamma J(\nabla u_f)\cdot\nabla H\dd x,
\qquad H|_{\partial\Omega}=h.
\end{equation}
The weak equation makes the pairing independent of the extension $H$.
These data determine the energy
\begin{equation}\label{eq:energy}
E_\gamma(f)=\frac{1}{p}\int_\Omega\gamma|\nabla u_f|^p\dd x
=\frac{1}{p}\langle\Lambda_\gamma^p(f),f\rangle.
\end{equation}
The inverse problem is to recover $\gamma$ from $\Lambda_\gamma^p$.

For $p=2$, the equation reduces to the scalar conductivity equation in Calder\'on's inverse boundary value problem~\cite{Calderon}.
The question is whether the conductivity is determined by the boundary voltages and the corresponding current fluxes, encoded by the Dirichlet-to-Neumann map.
Calder\'on established injectivity of the linearization at a constant conductivity.
Kohn and Vogelius~\cite{KV} showed that boundary measurements determine a smooth conductivity and all its derivatives at the boundary.
Sylvester and Uhlmann~\cite{SU} proved global uniqueness for smooth positive scalar conductivities in dimensions $n\ge3$ by constructing complex geometrical optics solutions.
In two dimensions, Nachman~\cite{Nachman} obtained global uniqueness and a reconstruction procedure for sufficiently regular conductivities, and Astala and P\"aiv\"arinta~\cite{AP} proved uniqueness for uniformly positive bounded measurable conductivities.
At lower regularity, Haberman~\cite{Haberman} proved uniqueness for uniformly elliptic conductivities in $W^{1,n}(\Omega)$ in dimensions $n=3,4$, while Caro and Rogers~\cite{CaroRogers} proved uniqueness for positive Lipschitz conductivities in all dimensions $n\ge3$.
For suitable proper subsets of the boundary, Kenig, Sj\"ostrand and Uhlmann~\cite{KSU} obtained partial-data uniqueness by combining boundary Carleman estimates with complex geometrical optics solutions.

The anisotropic problem has an additional invariance: pushing a conductivity tensor forward by a diffeomorphism that fixes the boundary leaves its Dirichlet-to-Neumann map unchanged.
Accordingly, uniqueness is formulated up to such changes of coordinates.
Lee and Uhlmann~\cite{LU} established uniqueness modulo this invariance for a class of real-analytic metrics under additional geometric and topological assumptions, and developed the boundary-symbol analysis used to recover boundary information.
For an introduction to the scalar and anisotropic Calder\'on problems, see~\cite{FSU}.
The distinction between the two formulations is relevant here: although the unknown weight is scalar, linearization of the weighted $p$-Laplace equation at a solution with nonvanishing gradient produces an anisotropic conductivity tensor.
We use the explicit formula for the linearized tensor and the equation for the background solution to remove the coordinate ambiguity and recover the scalar weight.

For the weighted $p$-Laplace equation, Salo and Zhong~\cite{SZ}
proved local and constructive determination of the boundary value of the
conductivity from the nonlinear Dirichlet-to-Neumann map. Their proof
works directly with the nonlinear equation and uses localized
$p$-harmonic functions. Brander~\cite{Brander} subsequently recovered
the full gradient of a sufficiently regular conductivity at the boundary
by combining localized boundary data with a Rellich identity.
Brander, Kar, and Salo~\cite{BKS} used exponentially growing Wolff
solutions and a monotonicity inequality to reconstruct the convex hull
of a penetrable inclusion with a conductivity jump. Brander, Harrach,
Kar, and Salo~\cite{BHKS} obtained constructive convex-hull recovery
for a monotone perturbation of a constant background, using both the
monotonicity and enclosure methods and allowing perturbations without
jump or smoothness assumptions.

For recovery of the conductivity throughout the domain, Guo, Kar, and
Salo~\cite{GKS} proved uniqueness for ordered positive Lipschitz
conductivities in two dimensions. In higher dimensions, their result
assumes that the lower conductivity is sufficiently close to a constant
in a H\"older norm, while the upper conductivity satisfies prescribed
ellipticity and H\"older bounds. The argument combines monotonicity
with solutions whose gradients do not vanish in the regions needed by
the proof. C\^arstea and Feizmohammadi~\cite{CF} established uniqueness
for arbitrary smooth positive weights in the plane. In dimensions
$n\geq3$, they proved uniqueness for positive real-analytic weights
with a sufficiently small derivative in a common direction, assuming
that the boundary has a flat neighbourhood. Their approach linearizes
at a solution without critical points and recovers both this solution
and the weight. They also observed that smooth weights constant in a
common known direction reduce, after linearization and a fixed
rescaling, to the isotropic Calder\'on problem.

Lin and Lin~\cite{LL} proved rigidity near the unit weight and local
rigidity near any smooth positive reference weight constant in one
direction, using the derivative of the nonlinear map at one affine
boundary value. They combine noncritical linearization with anisotropic
Calder\'on rigidity and use the special form of the linearized
conductivity tensors to remove the resulting diffeomorphism; this last
constitutive argument does not require smallness of the weights.
Related models include double-phase equations~\cite{CZ}, weighted
$p$-Laplacians with a linear second-order perturbation~\cite{CK}, doubly
nonlinear parabolic and elliptic equations~\cite{CG}, nonlinear
tomography based on monotonicity and the $p$-Laplace signature~\cite{PMT},
and inverse Robin spectral problems~\cite{BE}.

Linearization and higher-order linearization also play a central role in inverse problems for other semilinear and quasilinear elliptic equations~\cite{MU,WZ,LLLS,CFKKU}.
Gradient-product identities for anisotropic quasilinear equations are studied in~\cite{CFAniso}.
For the weighted $p$-Laplace equation, linearization at a noncritical background gives a uniformly elliptic equation, whereas interior critical points require separate arguments in the degenerate and singular ranges.

Our main result concerns smooth positive weights.
\begin{theorem}\label{thm:full}
Let $n\ge3$, $1<p<\infty$, $p\ne2$, and let $\gamma_1,\gamma_2\in C^\infty(\overline\Omega)$ be strictly positive.
Then
\[
\Lambda_{\gamma_1}^p=\Lambda_{\gamma_2}^p
\quad\Longrightarrow\quad \gamma_1=\gamma_2\quad\text{in }\Omega.
\]
\end{theorem}

Colbrook's preprint~\cite[Theorem~1.1]{Colbrook} states the same global uniqueness
result for the full nonlinear Dirichlet-to-Neumann map.
We developed our proof independently of Colbrook's work.

The proof proceeds through Theorem~\ref{qr:thm:single}: the complete second directional energy response at one input determines the weight when the reference solution is noncritical.
The response is prescribed for every smooth perturbation direction.
Proposition~\ref{thm:noncritical} supplies such a real reference solution for every smooth positive weight.

At a solution with $\inf_{\overline\Omega}|\nabla u|>0$, boundary linearization gives a uniformly elliptic conductivity equation with matrix
\begin{equation}\label{eq:linearized-tensor}
A=\gamma DJ(\nabla u)
=\gamma|\nabla u|^{p-2}
\left(I+(p-2)\frac{\nabla u\otimes\nabla u}{|\nabla u|^2}\right).
\end{equation}
This anisotropic matrix depends on both the unknown weight and the background gradient, and its boundary map is invariant under boundary-fixing changes of coordinates~\cite{LU}.
At critical points, the linearization is degenerate for $p>2$ and singular for $1<p<2$.
Section~\ref{sec:preliminaries} constructs the noncritical backgrounds, determines the boundary jets, and identifies the second energy limits with closed quadratic trace forms in both ranges of $p$.
These forms supply local Green kernels on the noncritical components attached to the boundary.
Homogeneity recovers the original flux from the quadratic response.
The boundary-symbol argument of Proposition~\ref{thm:boundary-jets}, applied in Lemma~\ref{qr:lem:jets}, then gives matching boundary jets of the coefficients.
The corresponding solution jets follow from the equation and the common Cauchy data.
Attaching a common exterior then identifies the kernels on a known open region.

Section~\ref{sec:local-extension} develops the shrinking-sphere continuation argument of~\cite[Sections 3--6]{OAILocal} for locally normalized Green kernels.
Parameter-dependent boundary estimates and geometric gluing extend the metric equality across a contact with the known region.
The constitutive relation~\eqref{eq:linearized-tensor}, together with the common source identity, removes the coordinate freedom.
An interior-ball argument propagates equality through $\Omega$, completing the proof in Section~\ref{sec:global-proof}.
Corollary~\ref{cor:general-reference-local} gives the direct consequence that one complete first DN derivative at a suitable fixed input determines nearby weights.

\section{Noncritical backgrounds and quadratic boundary forms}
\label{sec:preliminaries}
\label{sec:wolff}
\label{sec:cell-details}
\label{sec:boundary}
\label{sec:quadratic-forms}
\label{sec:degenerate-second-variation}
\label{sec:singular-second-variation}

We first construct a real solution with nonvanishing gradient for an arbitrary smooth positive weight.
We then recover the boundary jets from local linearizations and identify the second energy response with a quadratic trace form.
The form construction treats interior critical points separately in the ranges $p>2$ and $1<p<2$. When the construction domain is denoted by $D$, the energy and boundary map in \eqref{eq:DN} and \eqref{eq:energy} are understood on $D$.

\begin{proposition}\label{thm:noncritical}
Let $n\ge2$ and $1<p<\infty$.
For every smooth positive coefficient defined near the closure of a bounded domain, there is a smooth real solution on a neighbourhood of that closure with $\inf|\nabla u|>0$ there.
The boundary input may depend on the coefficient.
\end{proposition}

Guo, Kar, and Salo~\cite[Section~3]{GKS} suggested perturbing Wolff-type profiles to construct solutions with nonvanishing gradient.
We prove Proposition~\ref{thm:noncritical} for the given smooth positive weight by introducing a slow amplitude and phase in such a profile.
A finite expansion is corrected on a fixed bounded domain using a right inverse with unrestricted boundary trace.
The profile and pairing calculations are included at the end of the construction.

The real $p$-harmonic exponential profile is due to Wolff~\cite[Section~3]{Wolff}.
We use its formulation for $1<p<\infty$ in~\cite[Lemma~3.1]{SZ}, after a reflection and permutation of coordinates.
Write $x=(x_1,x_2,x')$ and let $h>0$ be the oscillation scale.
Let $w=w(s)$ be the periodic profile with $w(0)=1$ and $w'(0)=0$, where primes denote derivatives with respect to the periodic variable $s$.
It satisfies
\begin{equation}\label{eq:cell}
D w''+\bigl((p-1)w^2+(2p-3)(w')^2\bigr)w=0,
\qquad D=w^2+(p-1)(w')^2.
\end{equation}
Put $\rho^2=w^2+(w')^2$, and let $\phi$ be the continuous argument of $w+iw'$ with $\phi(0)=0$.
Direct differentiation gives
\begin{equation}\label{eq:polar-cell}
\frac{\rho'}{\rho}=-\frac{(p-2)ww'}{D},
\qquad \phi'=-\frac{(p-1)\rho^2}{D}.
\end{equation}
Since
\[
\frac{\dd\log\rho}{\dd\phi}
=\frac{p-2}{p-1}\cos\phi\sin\phi,
\]
the radius stays bounded above and below by positive constants.
The polar equation also gives
\[
\dd s=-\frac{\cos^2\phi+(p-1)\sin^2\phi}{p-1}\dd\phi.
\]
The period is $T=\pi p/(p-1)$, so the wavelength in $x_2$ is $hT$.
Thus $(w,w')$ never vanishes.

Set $Z(s)=(w(s),w'(s),0)$ and $B(s)=DJ(Z(s))$.
Write $J_i(\xi)$ for the $i$th component of $J(\xi)$, and abbreviate $J_i(Z(s))$ to $J_i$ in the cell equations.
The linearized cell operator is
\[
\cT v=(p-1)(B_{11}v+B_{12}v')+(B_{21}v+B_{22}v')'.
\]
Its two independent periodic zero modes are $w$ and $w'$, since
\[
ww''-(w')^2=-\frac{(p-1)\rho^4}{D}\ne0.
\]
Put $m=\rho^{-p}$ and write $\langle a,v\rangle_m=\int_0^T a(s)v(s)m(s)\dd s$ for the real weighted inner product on the period.
The identity $m'/m=pB_{12}/B_{22}$ shows that $m\cT$ is formally self-adjoint for $\dd s$.
The periodic equation $\cT v=F$ is therefore solvable precisely when
\begin{equation}\label{eq:cell-solvability}
\int_0^TmwF\dd s=\int_0^Tmw'F\dd s=0.
\end{equation}
On the weighted orthogonal complement of the two zero modes, it has a bounded inverse between the corresponding fixed Sobolev spaces.

Let $g=\log\gamma$ and consider
\[
u_h^0=e^{x_1/h+b(x)}w(x_2/h+\theta(x)).
\]
At the first nonzero order in the equation, the cell source, after removal of its common positive factor, is
\[
g_1J_1+g_2J_2+b_1C_1(w)+b_2C_2(w)
+\theta_1C_1(w')+\theta_2C_2(w'),
\]
where $C_i(v)=pB_{1i}v+2B_{2i}v'+B_{2i}'v$.
Subscripts on $b,\theta,g$ denote slow derivatives.
The nonzero cell pairings are
\begin{align}
\ip{w}{C_1(w)}_m=\ip{w'}{C_1(w')}_m&=\pi p,
&\ip{w}{C_2(w')}_m&=-\pi p,\nonumber\\
\ip{w'}{C_2(w)}_m&=\pi p,
&\ip{w}{J_1}_m&=\frac{\pi(p+2)}{4(p-1)},\label{eq:cell-pairings}\\
\ip{w'}{J_2}_m&=\frac{\pi(3p-2)}{4(p-1)}.\nonumber
\end{align}
All other mixed pairings vanish.
The integration by parts in \eqref{eq:pairing-reduction} below reduces these formulas to the determinant $\det B_{\{1,2\}}=(p-1)\rho^{2p-4}$ of the planar block of $B$ and the change of variable in \eqref{eq:polar-cell}.
In particular, the last two pairings are the integrals of $\cos^2\phi$ and $\sin^2\phi$ against the displayed expression for $\dd s$.

The two solvability conditions are
\begin{equation}\label{eq:transport}
b_1-\theta_2=-c_p g_1,
\qquad b_2+\theta_1=-s_p g_2,
\quad
c_p=\frac{p+2}{4p(p-1)},\qquad
s_p=\frac{3p-2}{4p(p-1)}.
\end{equation}
The transport equations couple the slow amplitude and phase.
The two parameters must therefore be solved for together; a local power of $\gamma$ alone does not in general give the leading amplitude.

Extend $g$ smoothly and cut it off outside a large bounded set, keeping it unchanged on a fixed construction domain $D$.
Treat $s\in\T_T=\R/(T\mathbb Z)$ as independent of $x$ and set
\[
Z_h(V)=Ve_1+V_se_2+h\nabla_xV.
\]
The chain rule gives the exact identity
\begin{equation}\label{eq:lifted-equation}
\diver(\gamma J(\nabla u_h))
=\gamma h^{-p}e^{(p-1)x_1/h}
\cE_h(V_h)\big|_{s=x_2/h},
\qquad u_h=e^{x_1/h}V_h(x,x_2/h),
\end{equation}
where
\begin{equation}\label{eq:Eh}
\cE_h(V)=(p-1)J_1(Z_h(V))+\partial_sJ_2(Z_h(V))
+h\bigl(\diver_xJ(Z_h(V))+\nabla g\cdot J(Z_h(V))\bigr).
\end{equation}

\begin{lemma}\label{lem:finite-expansion}
For any integers $N\ge1$ and $k\ge0$, there are real smooth periodic functions $V_h$ such that, on $D\times\T_T$,
\[
\|\cE_h(V_h)\|_{C^k}\le C_{N,k}h^{N+1},
\qquad
Z_h(V_h)=e^{b_0}(w(s+\theta_0),w'(s+\theta_0),0)+O(h),
\]
where $(b_0,\theta_0)$ satisfies \eqref{eq:transport}.
\end{lemma}
\begin{proof}
Write $C(b,\theta)=e^bw_\theta$, with $w_\theta=w(s+\theta(x))$ and $m_\theta=m(s+\theta(x))$. At fixed $x$, let $\cT_\theta$ be $\cT$ with its coefficients evaluated at $s+\theta(x)$, and let $\Pi_\theta$ be the orthogonal projection onto $\operatorname{span}\{w_\theta,\partial_sw_\theta\}$ in $L^2(m_\theta\dd s)$. The adjoint of $\cT_\theta$ in ordinary $L^2(\dd s)$ has kernel $\operatorname{span}\{m_\theta w_\theta,m_\theta\partial_sw_\theta\}$.

For arbitrary smooth $b,\theta$, let $S_j$ be the coefficient of $h^j$ in $\cE_h(C+\sum_{1\le k<j}h^kR_k)$. Adding $h^jR_j$ contributes $e^{(p-2)b}\cT_\theta R_j$ at order $h^j$. We use the periodic inverse to determine $R_j$ from
\[
e^{(p-2)b}\cT_\theta R_j=-(I-\Pi_\theta)S_j,
\qquad \Pi_\theta R_j=0.
\]
Thus $R_j$ depends smoothly on finitely many derivatives of $b,\theta,g$.

Pairing the residual with $w_\theta,\partial_sw_\theta$ in $L^2(m_\theta\dd s)$ and dividing by $\pi p e^{(p-1)b}$ gives the two remaining equations in the form
\[
h\cF_0(b,\theta,g)+h^2\cF_1(b,\theta,g)+\cdots,
\qquad
\cF_0=(b_1-\theta_2+c_pg_1,\ b_2+\theta_1+s_pg_2).
\]
Choose finite expansions $b_h=b_0+\sum_{j=1}^{N-1}h^jb_j^{\flat}$ and $\theta_h=\theta_0+\sum_{j=1}^{N-1}h^j\theta_j^{\flat}$.
The coefficient of $h$ gives \eqref{eq:transport}. For $1\le j\le N-1$, the coefficient of $h^{j+1}$ gives $(\partial_1+i\partial_2)(b_j^{\flat}+i\theta_j^{\flat})=G_j$, where the source $G_j$ is determined by the lower-order pairs.
Multiply the source by a fixed slow cutoff equal to one near $\overline D$, and apply the planar Cauchy transform~\cite[Sections~4.3.2, 4.7.2]{AIM} with $x'$ as a parameter.
This gives a smooth real pair on $D$.
Then
\[
V_h=C(b_h,\theta_h)+\sum_{j=1}^Nh^jR_j(b_h,\theta_h,g)
\]
has the asserted residual by Taylor expansion away from zero gradient.
Expanding the full family $C(b_h,\theta_h)$ retains the mixed terms in the zero-mode parameters; the construction uses finitely many terms.
\end{proof}

For the unmodulated solution $u_h^{\mathrm{free}}(x)=e^{x_1/h}w(x_2/h)$, define the map $F_h^{\mathrm{free}}(x)=(X,Y,Z)$ by
\begin{equation}\label{eq:free-coordinates}
X=x_1+h\log\rho(x_2/h),\qquad
Y=-\frac{h\phi(x_2/h)}{\sqrt{p-1}},\qquad Z=x'.
\end{equation}
The planar Jacobian is
\[
\begin{pmatrix}1&-\frac{B_{12}}{B_{22}}\\[4pt]
0&\frac{\sqrt{p-1}\rho^2}{D}\end{pmatrix}.
\]
The conductivity transformation is $(F_*A)(F(x))=DF(x)A(x)DF(x)^{\mathsf T}/|\det DF(x)|$. The planar matrix identity \eqref{eq:free-planar-product} below gives
\begin{equation}\label{eq:free-pushforward}
(F_h^{\mathrm{free}})_*DJ(\nabla u_h^{\mathrm{free}})
=h^{2-p}\sqrt{p-1}\,e^{(p-2)X/h}K_h(Y),
\quad K_h=\operatorname{diag}(1,1,a_h,\ldots,a_h),
\end{equation}
where
\[
a_h(Y)=\frac{\cos^2(\sqrt{p-1}Y/h)}{p-1}
+\sin^2(\sqrt{p-1}Y/h).
\]
The background becomes $e^{X/h}\cos(\sqrt{p-1}Y/h)$.
Writing a correction as $e^{X/h}r$ and removing positive scalar factors therefore gives the free operator
\begin{equation}\label{eq:free-Q}
Q_h=\partial_X^2+\partial_Y^2+a_h(Y)\Delta_Z
+\frac{p}{h}\partial_X+\frac{p-1}{h^2}.
\end{equation}
Here $\Delta_Z$ is the Laplacian in the $Z$ variables and is zero when $n=2$.

For a modulated approximation, use the map $F_h(x)=(X,Y,Z)$ given by
\begin{equation}\label{eq:modulated-coordinates}
X=x_1+hb_0(x)+h\log\rho(x_2/h+\theta_0(x)),\quad
Y=-\frac{h\phi(x_2/h+\theta_0(x))}{\sqrt{p-1}},\quad Z=x'.
\end{equation}
This is uniformly bi-Lipschitz for small $h$.
Indeed, $Y$ determines $t=\phi^{-1}(-\sqrt{p-1}Y/h)$ and the inverse equations are
\[
x_1=X-h\log\rho(t)-hb_0(x),
\qquad x_2=ht-h\theta_0(x),\qquad x'=Z.
\]
Their right side is a contraction in the unknown point, with Lipschitz constant $O(h)$.
Write $D_x$ for the physical construction domain of Lemma~\ref{lem:finite-expansion}, chosen to contain $\overline\Omega$ in its interior.
The period of $\phi'$ gives $F_h(x)=F_0(x)+O(h)$ uniformly on $D_x$, where $F_0(x)=(x_1,2\sqrt{p-1}\,x_2/p,x')$.
Choose fixed smooth domains $F_0(\overline\Omega)\subset D_1\subset D\subset F_0(D_x)$ with $\overline{D_1}\subset D$ and $\overline D\subset F_0(D_x)$.
The inverse equations above then give $F_h(\overline\Omega)\subset D_1$ and $\overline D\subset F_h(D_x)$ for all sufficiently small $h$.

To compare the two linearizations, write $F_h=F_h^{\mathrm{free}}\circ[x+h(b_0,\theta_0,0)]$. The derivative of the inner map is $I+O(h)$. For the approximation $u_h$ in \eqref{eq:lifted-equation}, Lemma~\ref{lem:finite-expansion} gives
\[
h e^{-X/h}(\nabla_xu_h)\circ F_h^{-1}
=(\cos\varphi,\sin\varphi,0)+O(h),
\qquad \varphi=-\sqrt{p-1}Y/h.
\]
The same remainder bound holds after applying any fixed number of derivatives $h\partial$. By homogeneity and the conductivity transformation, the pushed-forward linearized conductivity of the approximation has the form
\[
h^{2-p}\sqrt{p-1}\,e^{(p-2)X/h}
(\gamma\circ F_h^{-1})(K_h+hE_h),
\]
where every fixed-order semiclassical derivative of $E_h$ is bounded.
Its normalized linearization is
\begin{equation}\label{eq:perturbed-L}
L_h=Q_h+\delta a_{ij}\partial_i\partial_j
+\beta_i\partial_i+c,
\end{equation}
with
\begin{equation}\label{eq:coefficient-orders}
|\partial^\alpha\delta a_{ij}|\le C_\alpha h^{1-|\alpha|},
\quad |\partial^\alpha\beta_i|\le C_\alpha h^{-|\alpha|},
\quad |\partial^\alpha c|\le C_\alpha h^{-1-|\alpha|}.
\end{equation}
The $O(h)$ size of the principal perturbation permits its absorption in the estimate below.

Fix $T_0$ with $D\subset\{|X|<T_0\}$ and let $\|\cdot\|_2$ denote the Lebesgue $L^2$ norm.
On the transverse $L^2$ space, let
\[
H_h=-\partial_Y^2-a_h(Y)\Delta_Z\ge0
\]
be the Friedrichs realization associated with its closed nonnegative quadratic form; see~\cite[Chapter~VI]{Kato}.
It is self-adjoint and independent of $X$.
With $\tau=h^{-1}$,
\[
Q_h=\left(\partial_X+\frac{p\tau}{2}\right)^2-H_h-\frac{(p-2)^2\tau^2}{4}.
\]
Choose $\psi=M_0X^2/2$ and $a=p\tau/2-M_0X$.
On compactly supported smooth functions, $e^\psi Q_he^{-\psi}=S+K$, where
\[
S=\partial_X^2-H_h+a^2-\frac{(p-2)^2\tau^2}{4},
\qquad K=2a\partial_X+a'.
\]
The operators $S$ and $K$ are respectively formally self-adjoint and formally skew-adjoint, and their commutator is
\begin{equation}\label{eq:commutator}
[S,K]=-4M_0\partial_X^2+4M_0a^2.
\end{equation}
For $\tau$ sufficiently large relative to $M_0$ and $T_0$, this gives
\begin{equation}\label{eq:carleman}
\tau\|v\|_2+\|\partial_Xv\|_2+\|H_h^{1/2}v\|_2
\le\frac{C}{\sqrt{M_0}}\|e^\psi Q_he^{-\psi}v\|_2.
\end{equation}
The first two terms follow from \eqref{eq:commutator}.
The third follows by also taking the real part of the pairing of $e^\psi Q_he^{-\psi}v$ with $v$.
The commutator uses the positivity and $X$-independence of $H_h$, so its constants are uniform in the transverse oscillations of $a_h$.

Define $\|v\|_{H_h^s}=\sum_{|\alpha|\le s}\|(h\partial)^\alpha v\|_2$.
Rescaling balls of radius $h$ and applying interior elliptic estimates~\cite[Chapter~8]{GT} gives
\begin{equation}\label{eq:scaled-H2}
\|v\|_{H_h^2}
\le C\bigl(h^2\|e^\psi Q_he^{-\psi}v\|_2+\|v\|_2\bigr).
\end{equation}
Together with \eqref{eq:coefficient-orders}, this yields
\[
\|e^\psi(L_h-Q_h)e^{-\psi}v\|_2
\le Ch^{-1}\|v\|_{H_h^2}
\le C(h+M_0^{-1/2})\|e^\psi Q_he^{-\psi}v\|_2.
\]
First fix $M_0$ sufficiently large, and then choose $h$ sufficiently small to absorb the perturbation.

We record the dependence on the convexification parameter.
Assume initially that $M_0\ge1$ and $hM_0T_0\le p/4$, and put $\eps=hM_0$.
In $h^2e^\psi Q_he^{-\psi}$, the coefficient of $h\partial_X$ is $p-2\eps X$, and the zeroth-order coefficient is $(p-1)-p\eps X+\eps^2X^2-h\eps$.
The constants in the rescaled elliptic estimate are therefore uniform before $M_0$ is fixed.
In the perturbation, $h\partial_X$ is replaced by $h\partial_X-\eps X$, so the same uniformity holds in the absorption estimate.
The bounded Gaussian weight is removed only after $M_0$ is fixed.
The resulting constant may grow with $M_0$, but not with $h$.

For the adjoint, the same calculation applies with the following change.
For $e^\psi L_h^*e^{-\psi}$, the free calculation has $a=-p\tau/2-M_0X$ and again $a'=-M_0$.
The additional terms in the formal adjoint satisfy \eqref{eq:coefficient-orders}.
Hence
\begin{equation}\label{eq:adjoint-estimate}
\|v\|_2\le Ch\|L_h^*v\|_2,
\qquad v\in C_c^\infty(D).
\end{equation}

\begin{lemma}\label{lem:right-inverse}
Let $D_1\subset D$ be fixed smooth bounded domains with $\overline{D_1}\subset D$.
For every fixed integer $s\ge0$, there is a real linear right inverse $G_h:H^s(D_1)\to H^{s+2}(D_1)$ such that
\[
L_hG_hf=f\quad\text{in }D_1,
\qquad
\|G_hf\|_{H^{s+2}(D_1)}\le C_sh^{-s-1}\|f\|_{H^s(D_1)}.
\]
The boundary trace of $G_hf$ is unrestricted.
\end{lemma}
\begin{proof}
The Hahn--Banach and Riesz representation theorems, applied to \eqref{eq:adjoint-estimate}, give a bounded real linear $L^2$ right inverse on $D$, with norm at most $Ch$; choose the solution of minimum $L^2$ norm.
Extend $f$ from $D_1$ to $D$ by one Sobolev extension operator $E$ bounded on $H^j$ for $0\le j\le s+2$, apply the $L^2$ inverse, and restrict its solution $u$ to $D_1$.
Multiplying the order-$j$ extension estimates by $h^j$ and summing gives $\|Ef\|_{H_h^s(D)}\le C_s\|f\|_{H_h^s(D_1)}$ for $0<h\le1$.
On fixed intermediate domains $D_1\subset D_2\subset D$ with $\overline{D_1}\subset D_2$ and $\overline{D_2}\subset D$, rescaled interior regularity gives
\[
\|u\|_{H_h^{s+2}(D_1)}
\le C_s\bigl(h^2\|Ef\|_{H_h^s(D_2)}+\|u\|_{L^2(D_2)}\bigr)
\le C_sh\|f\|_{H_h^s(D_1)}.
\]
Returning to unscaled norms proves the assertion.
The power of $h$ is independent of the order of the finite expansion; the constant may depend on that order.
The fixed extension keeps the inverse on the same domain throughout the nonlinear iteration.
\end{proof}

Let $u_h^{\mathrm{app}}(x)=e^{x_1/h}V_h(x,x_2/h)$ be the finite approximation in \eqref{eq:lifted-equation} with $V_h$ from Lemma~\ref{lem:finite-expansion}.
Write $u\circ F_h^{-1}=u_h^{\mathrm{app}}\circ F_h^{-1}+e^{X/h}r$ and normalize the equation so that the derivative at $r=0$ is $h^2L_h$.
To write the normalized equation explicitly, put
\[
M=(DF_h)\circ F_h^{-1},\quad j=\det M,
\quad a=h e^{-X/h}\bigl((\nabla_xu_h^{\mathrm{app}})\circ F_h^{-1}\bigr).
\]
Here $e_X$ is the coordinate unit vector in the $X$ direction, and unmarked derivatives in the normalized equation are taken in the adapted coordinates. Then
\[
(\nabla_xu)\circ F_h^{-1}
=h^{-1}e^{X/h}\bigl(a+M^{\mathsf T}(re_X+h\nabla r)\bigr).
\]
With $C=(\gamma\circ F_h^{-1})M/j$, the pushed-forward equation after removal of the exponential factor is exactly
\[
(p-1)e_X\cdot C J\bigl(a+M^{\mathsf T}(re_X+h\nabla r)\bigr)
+h\diver\!\left(C J\bigl(a+M^{\mathsf T}(re_X+h\nabla r)\bigr)\right)=0.
\]
Dividing the left-hand side by $\sqrt{p-1}\,(\gamma\circ F_h^{-1})$ defines $\mathcal P_h(r)$ with $D\mathcal P_h(0)=h^2L_h$.
All fixed-order semiclassical derivatives of $a,M,C$ are bounded, and $a$ is uniformly separated from zero.

Fix an integer $s>n/2$. For $k\le s+2$ write
\[
 |v|_{k,h}=h^{-n/2}\|v\|_{H_h^k(D_1)}.
\]
This is the $H^k$ norm of $v(h\,\cdot)$ on $h^{-1}D_1$ with the same derivative-sum convention.
A fixed Sobolev extension from $D_1$ to $\R^n$, bounded at each order through $s+2$, gives a uniformly bounded extension on the dilated domains by the preceding weighted estimate.
Thus the Sobolev embedding and product estimates on $h^{-1}D_1$ have constants independent of $h$.
The estimate in the proof of Lemma~\ref{lem:right-inverse} gives
\begin{equation}\label{eq:nonlinear-inverse}
 |R_h f|_{s+2,h}\le C_sh^{-1}|f|_{s,h},\qquad R_h=h^{-2}G_h .
\end{equation}

Put $z_r=M^{\mathsf T}(re_X+h\nabla r)$ and $\mathcal N_h(r)=\mathcal P_h(r)-\mathcal P_h(0)-h^2L_hr$.
In the dilated variables, $a,M,C$ and the normalizing factor have uniformly bounded derivatives through order $s+1$, and $|z_r|_{s+1,h}\le C|r|_{s+2,h}$.
On a fixed sufficiently small ball in $|\cdot|_{s+2,h}$, the segment from $a$ to $a+z_r$ stays a uniform distance from zero.
For $R(a,z)=J(a+z)-J(a)-DJ(a)z$, the difference $R(a,z)-R(a,w)$ equals
\[
 \int_0^1\bigl(DJ(a+w+\theta(z-w))-DJ(a)\bigr)(z-w)\,\dd\theta .
\]
The bracket vanishes at $w+\theta(z-w)=0$.
The Sobolev product and composition estimates in the dilated variables~\cite[Chapter~13]{Taylor} therefore bound its $H^{s+1}$ norm by $C(|w|_{s+1,h}+|z|_{s+1,h})$.
Indeed, differentiating the bracket by the chain rule gives products containing a derivative of its increment, or a difference of smooth coefficients bounded by the increment itself.
All derivatives falling on $a$ are bounded multipliers.
Multiplication by $C$ and application of $h\diver$ in the flux equation now yield
\begin{equation}\label{eq:quadratic-remainder}
 |\mathcal N_h(r)-\mathcal N_h(t)|_{s,h}
 \le C\bigl(|r|_{s+2,h}+|t|_{s+2,h}\bigr)|r-t|_{s+2,h}.
\end{equation}

At $y=F_h(x)$, the change of variables in \eqref{eq:lifted-equation} gives
\[
 \mathcal P_h(0)(y)
 =\frac{e^{(p-1)(x_1-X)/h}}{\sqrt{p-1}\,j(y)}\,\cE_h(V_h)(x,x_2/h).
\]
The prefactor and its fixed-order semiclassical derivatives are bounded.
Diagonal evaluation and composition with $F_h^{-1}$ preserve the bound $O(h^{N+1})$ for each of the first $s$ semiclassical derivatives, by Lemma~\ref{lem:finite-expansion} with $k=s$.
Consequently $|\mathcal P_h(0)|_{s,h}\le C_N h^{N+1-n/2}$.
Choose $N=\lfloor n/2\rfloor+3$ and let $|r|_{s+2,h}\le h^2$.
By \eqref{eq:nonlinear-inverse} and \eqref{eq:quadratic-remainder}, the map
\[
 r\longmapsto-R_h\bigl(\mathcal P_h(0)+\mathcal N_h(r)\bigr)
\]
has image of norm at most $C_N h^{N-n/2}+Ch^3=o(h^2)$ and Lipschitz constant at most $Ch$ on this ball.
Its real fixed point gives an exact solution.
The relative gradient correction is controlled by $re_X+h\nabla r$ and tends to zero uniformly.
The approximate relative gradient is bounded away from zero, so the exact solution is noncritical on the desired compact set.
Nondegenerate elliptic regularity then gives smoothness in its neighbourhood.
This proves Proposition~\ref{thm:noncritical}.

We compute the pairings in \eqref{eq:cell-pairings} and fix the normalization of the two transport equations.
In the following calculations, $s$ is the periodic cell variable, while $\varphi$ is its continuously decreasing polar angle.
Write $c=\cos\varphi$, $t=\sin\varphi$, and $d=c^2+(p-1)t^2$.
Integration of \eqref{eq:polar-cell}, with $w(0)=1$ and $w'(0)=0$, gives
\begin{equation}\label{eq:explicit-cell}
\rho=\exp\!\left(\frac{p-2}{2(p-1)}\sin^2\varphi\right),
\qquad
s=-\frac{p\varphi}{2(p-1)}
+\frac{p-2}{4(p-1)}\sin(2\varphi),
\qquad w=\rho\cos\varphi.
\end{equation}
Here $ds/d\varphi=-d/(p-1)<0$, so the middle identity has a smooth inverse on the real line.
Direct differentiation gives $w'=\rho t$.
Increasing $s$ by $T=\pi p/(p-1)$ decreases $\varphi$ by $2\pi$; both $w$ and $w'$ are therefore periodic.
The displayed exponential is bounded above and below by positive constants for each fixed $p>1$.

Let $B=DJ(Z)$ and $m=\rho^{-p}$ as before. Write $B_{\mathrm{pl}}$ for the planar block of $B$.
Then
\[
B_{\mathrm{pl}}=\rho^{p-2}
\begin{pmatrix}
1+(p-2)c^2 &(p-2)ct\\
(p-2)ct &d
\end{pmatrix},
\qquad \det B_{\mathrm{pl}}=(p-1)\rho^{2p-4}.
\]
For any periodic smooth $a,v$, integration by parts in the last term of $C_i(v)$ gives
\begin{align*}
\langle a,C_i(v)\rangle_m
&=\int_0^T m\left(
p\left(B_{1i}-\frac{B_{12}}{B_{22}}B_{2i}\right)av
+B_{2i}(av'-a'v)\right)\dd s.
\end{align*}
We used $m'/m=pB_{12}/B_{22}$.
Thus
\begin{align}
\langle a,C_1(v)\rangle_m
&=\int_0^T m\left(
\frac{p\det B_{\mathrm{pl}}}{B_{22}}av+B_{12}(av'-a'v)
\right)\dd s,\label{eq:pairing-reduction}\\
\langle a,C_2(v)\rangle_m
&=\int_0^T m B_{22}(av'-a'v)\dd s.\nonumber
\end{align}
The Wronskian of the two modes is $ww''-(w')^2=-(p-1)\rho^2/d$.
Consequently,
\[
\langle w,C_2(w')\rangle_m=-(p-1)T=-\pi p,
\qquad
\langle w',C_2(w)\rangle_m=\pi p,
\]
and the two diagonal $C_2$ pairings vanish.
For the diagonal $C_1$ pairings, the Wronskian term vanishes and the substitution $ds=-d\,d\varphi/(p-1)$ gives
\[
\langle w,C_1(w)\rangle_m
=p\int_0^{2\pi}\cos^2\varphi\dd\varphi=\pi p,
\qquad
\langle w',C_1(w')\rangle_m=\pi p.
\]
For $(a,v)=(w,w')$ and $(w',w)$, the integrands in \eqref{eq:pairing-reduction} reduce, respectively, to $2(p-1)ct/d$ and $2(p-1)^2ct/d$.
Their integrals vanish.

Finally $mwJ_1=c^2$ and $mw'J_2=t^2$.
The elementary integrals
\[
\int_0^{2\pi}c^4\dd\varphi
=\int_0^{2\pi}t^4\dd\varphi=\frac{3\pi}{4},
\qquad
\int_0^{2\pi}c^2t^2\dd\varphi=\frac{\pi}{4}
\]
give
\[
\langle w,J_1\rangle_m=\frac{\pi(p+2)}{4(p-1)},
\qquad
\langle w',J_2\rangle_m=\frac{\pi(3p-2)}{4(p-1)}.
\]
The other two source pairings vanish by oddness.
Dividing the two solvability equations by $\pi p$ proves \eqref{eq:transport} with exactly the constants stated there.

The same formulas check the free coordinate change.
After its common positive scalar factor is removed, put
\[
M_{\mathrm{pl}}=\begin{pmatrix}1&-\frac{(p-2)ct}{d}\\[4pt]0&\frac{\sqrt{p-1}}{d}\end{pmatrix}.
\]
Matrix multiplication gives
\begin{equation}\label{eq:free-planar-product}
M_{\mathrm{pl}}\left(\frac{B_{\mathrm{pl}}}{\rho^{p-2}}\right)M_{\mathrm{pl}}^{\mathsf T}=\frac{p-1}{d}I,
\qquad \det M_{\mathrm{pl}}=\frac{\sqrt{p-1}}{d}.
\end{equation}
Division by this determinant makes the planar block $\sqrt{p-1}I$.
The transverse block is $d/\sqrt{p-1}$, whose ratio to the planar factor is $d/(p-1)=\cos^2\varphi/(p-1)+\sin^2\varphi$.
This is the coefficient in \eqref{eq:free-pushforward} and supplies a direct verification of the free normal form.

We next show that the nonlinear boundary map determines the full boundary jet of the weight.

\begin{proposition}\label{thm:boundary-jets}
Let $n\ge2$ and $1<p<\infty$.
Equality of the nonlinear maps for two smooth positive coefficients gives equality of all normal derivatives of the coefficients on the boundary.
\end{proposition}

The recovery of coefficient and solution jets from anisotropic boundary data follows the strategy of C\^arstea and Feizmohammadi~\cite[Section~4]{CF}.
We use a local form of their noncritical linearization~\cite[Proposition~2.3]{CF} and compare the complete boundary symbols of auxiliary uniformly elliptic operators.
Local limits of the nonlinear difference quotients determine these symbols on each noncritical boundary patch.

Fix $x_0\in\partial\Omega$.
Choose a nonconstant smooth boundary function $f\le1$ that equals one on a neighbourhood of $x_0$ and is strictly less than one away from a slightly larger patch.
Let $u_j$ solve \eqref{eq:forward} with coefficient $\gamma_j$ and boundary value $f$.
The strong maximum principle gives $u_j<1$ in $\Omega$.
Let $\nu$ denote the Euclidean outward unit normal. The Hopf lemma gives $\partial_\nu u_j(x_0)>0$.

To obtain the Hopf boundary estimate, consider an annulus inside a ball tangent to the boundary at $x_0$.
For a smooth positive weight, the function
\[
b(x)=e^{-a|x-y|^2}-e^{-aR^2}
\]
satisfies $\diver(\gamma_jJ(\nabla b))\ge0$ when $a$ is sufficiently large.
Comparing a small positive multiple of $b$ with $1-u_j$ proves the strict normal derivative assertion.
Boundary $C^{1,\alpha}$ regularity~\cite{Lieberman} gives a common neighbourhood of $x_0$ in which both gradients are bounded away from zero.
Schauder estimates and bootstrapping~\cite[Chapter~6]{GT} then give smoothness up to the boundary in this neighbourhood.

Set $A_j=\gamma_jDJ(\nabla u_j)$ in this neighbourhood.
For a fixed real $h\in C^\infty(\partial\Omega)$, let $u_{j,s}$ have boundary value $f+sh$, and put
\[
w_{j,s}=\frac{u_{j,s}-u_j}{s}.
\]
Comparison with $u_j\pm|s|\|h\|_\infty$ yields
\begin{equation}\label{eq:local-difference-bound}
\|w_{j,s}\|_{L^\infty(\Omega)}\le\|h\|_{L^\infty(\partial\Omega)}.
\end{equation}
Uniform boundary regularity, compactness, and uniqueness of the weak solution imply $u_{j,s}\to u_j$ in $C^1(\overline\Omega)$.
Thus, in a smaller fixed boundary neighbourhood, the entire segment between the two gradients avoids zero and
\[
\diver(A_{j,s}\nabla w_{j,s})=0,
\qquad
A_{j,s}=\gamma_j\int_0^1
DJ\bigl(\nabla u_j+t(\nabla u_{j,s}-\nabla u_j)\bigr)\dd t.
\]
Local nondegenerate regularity and bootstrapping give $A_{j,s}\to A_j$ in every fixed smooth norm on smaller neighbourhoods.
By \eqref{eq:local-difference-bound}, a common subsequence has limits $W_{j,h}$, smooth up to the local boundary, satisfying
\begin{equation}\label{eq:local-limit}
\diver(A_j\nabla W_{j,h})=0,
\qquad W_{j,h}|_{\partial\Omega}=h,
\qquad \|W_{j,h}\|_\infty\le\|h\|_\infty.
\end{equation}
Equality of the nonlinear boundary maps and passage to the limit on this fixed neighbourhood give
\begin{equation}\label{eq:common-local-conormal}
(A_1\nabla W_{1,h})\cdot\nu
=(A_2\nabla W_{2,h})\cdot\nu
\end{equation}
on the smaller boundary patch.
For each $h$, choose such a common subsequence.
The comparison below uses its uniform supremum bound and local conormal identity.

Extend each local matrix $A_j$ to a smooth symmetric uniformly positive matrix $\widehat A_j$ on $\overline\Omega$, keeping it unchanged near $x_0$.
A cutoff and a convex combination with the identity give such an extension.
Denote its linear Dirichlet-to-Neumann operator by $B_j$.
This is a self-adjoint classical pseudodifferential operator of order one; see~\cite{LU} and~\cite[Chapters~18, 20]{HormanderIII}.
Let $v_{j,h}$ be the corresponding linear solution with boundary value $h$.
The maximum principle gives $\|v_{j,h}\|_\infty\le\|h\|_\infty$.

In the local neighbourhood, $z_{j,h}=W_{j,h}-v_{j,h}$ solves the homogeneous $A_j$ equation, vanishes on the outer boundary, and has supremum norm at most $2\|h\|_\infty$.
Choose a real $\chi\in C_c^\infty(\partial\Omega)$ supported in a smaller patch and equal to one near $x_0$.
Local homogeneous boundary estimates~\cite[Chapter~6]{GT}, applied away from the artificial sides of the neighbourhood, and \eqref{eq:common-local-conormal} imply
\begin{equation}\label{eq:smoothing-one-side}
\|\chi(B_1-B_2)h\|_{H^m(\partial\Omega)}
\le C_m\|h\|_\infty
\le C_m\|h\|_{H^{s_0}(\partial\Omega)},
\qquad s_0>\frac{n-1}{2},
\end{equation}
for every integer $m\ge0$.
The constants $C_m$ are independent of $h$ because the local corrections have zero outer boundary value.
The higher regularity used to extract the limits therefore introduces no higher boundary norm in \eqref{eq:smoothing-one-side}.

The operator $K=\chi(B_1-B_2)\chi$ is linear and self-adjoint.
Let $(e_j)$ be an orthonormal basis of $L^2(\partial\Omega,\mathrm dS)$ with $-\Delta_{\partial\Omega}e_j=\lambda_j e_j$.
Put $\ell_j=(1+\lambda_j)^{1/2}$ and $K_{ij}=\langle Ke_j,e_i\rangle_{L^2(\partial\Omega,\mathrm dS)}$.
The estimate above and self-adjointness give
\[
|K_{ij}|\le C_m\ell_i^{-m}\ell_j^{s_0},
\qquad
|K_{ij}|\le C_m\ell_j^{-m}\ell_i^{s_0}.
\]
Taking the geometric mean shows that $|K_{ij}|\le C_m(\ell_i\ell_j)^{-(m-s_0)/2}$.
Since $m$ is arbitrary, the Schwartz kernel of $K$ is smooth.
It follows that $B_1$ and $B_2$ have the same complete symbol near $x_0$.
The choice of the interior extensions has no effect on this local symbol.

We use Euclidean boundary normal coordinates $(y,t)$, where $t$ increases inward and the known Euclidean metric is $\dd t^2+g_{\alpha\beta}(y,t)\dd y^\alpha\dd y^\beta$.
Write $\mu=\sqrt{\det(g_{\alpha\beta})}$.
After multiplication by this coordinate density, a symmetric conductivity matrix has the block form
\[
\widetilde A=\begin{pmatrix}D&b\\ b^{\mathsf T}&c\end{pmatrix},
\qquad S=D-c^{-1}bb^{\mathsf T}>0.
\]
For a linear solution $U$, define the inward flux $v=cU_t+B_0U$, where $B_0=b^\alpha\partial_\alpha$, and set $L_S=-\diver_y(S\nabla_y)$.
The equation is equivalent to
\[
U_t=c^{-1}v-c^{-1}B_0U,
\qquad v_t=B_0^*c^{-1}v+L_SU.
\]
Here the adjoint is taken with respect to $\dd y$.
The decaying branch of the elliptic factorization is $v=-\mathcal K(t)U$, modulo operators with smooth kernels.
The standard boundary factorization, as in~\cite{LU}, therefore gives the formal operator equation
\begin{equation}\label{eq:riccati}
\mathcal K_t=\mathcal Kc^{-1}\mathcal K
+\mathcal Kc^{-1}B_0+B_0^*c^{-1}\mathcal K-L_S.
\end{equation}
At $t=0$, $\mathcal K$ is the physical outward Dirichlet-to-Neumann operator multiplied by the known density $\mu(y,0)$, modulo a smoothing operator.
Its principal symbol is
\begin{equation}\label{eq:kappa}
\kappa=\bigl(cD^{\alpha\beta}\xi_\alpha\xi_\beta
-(b^\alpha\xi_\alpha)^2\bigr)^{1/2}.
\end{equation}
If $k\sim k_1+k_0+k_{-1}+\cdots$ is its full symbol, then $k_1=\kappa$ and
\begin{equation}\label{eq:symbol-top-jet}
k_{1-j}=\left(\frac{c}{2\kappa}\right)^j\partial_t^j\kappa+F_j,
\qquad j\ge1,
\end{equation}
where $F_j$ depends only on normal derivatives of $\widetilde A$ of order at most $j-1$ and their tangential derivatives.
Indeed, at homogeneous order $2-j$ in \eqref{eq:riccati}, the new symbol occurs only as $2\kappa c^{-1}k_{1-j}$, whereas the left side differentiates $k_{2-j}$.
The principal products involving $B_0$ cancel; their composition remainders contain only tangential or frequency derivatives.
Differentiating the previously obtained prefactor introduces normal derivatives of order at most $j-1$.
This proves \eqref{eq:symbol-top-jet} by induction.

For either nonlinear solution, put
\[
T=\nabla_{g_{\tan}}u,
\quad N=u_t,
\quad r^2=|T|_g^2+N^2,
\quad a=\gamma r^{p-2},
\quad \beta=1+(p-2)\frac{N^2}{r^2}>0.
\]
Here $g_{\tan}$ is the induced metric on the parallel hypersurface at depth $t$, with coefficients $g_{\alpha\beta}$ as above. We write $T\cdot\xi=T^\alpha\xi_\alpha$.
The density matrix associated with \eqref{eq:linearized-tensor} satisfies
\[
c=\mu a\beta,
\qquad b^\alpha=\mu a(p-2)\frac{NT^\alpha}{r^2},
\qquad
D^{\alpha\beta}=\mu a\bigl(g^{\alpha\beta}
+(p-2)\frac{T^\alpha T^\beta}{r^2}\bigr).
\]
Consequently,
\begin{equation}\label{eq:p-boundary-symbol}
\kappa^2=(\mu a)^2
\left(\beta|\xi|_g^2+(p-2)\frac{(T\cdot\xi)^2}{r^2}\right).
\end{equation}
For the plateau input, $T=0$ on the boundary patch.
At a boundary point where $T\ne0$, choose the tangential covector $\xi$ parallel to the metric dual of $T$. Where $T=0$, choose any nonzero tangential covector.
In either case,
\begin{equation}\label{eq:parallel-symbol}
\kappa=\mu a\sqrt{p-1}\,|\xi|_g.
\end{equation}
We record the general version because it will also be used for coefficient variations at arbitrary noncritical inputs.

Equality of principal symbols gives $a_1=a_2$ on the patch.
Equality of nonlinear fluxes gives $a_1N_1=a_2N_2$, with the common inward-normal sign cancelling on both sides.
Thus $N_1=N_2$ and $\gamma_1=\gamma_2$ at the boundary.

Suppose inductively that the normal derivatives of the conductivities agree through order $j-1$, and those of the solutions agree through order $j$, where $j\ge1$.
These are identities of functions on the patch, so all their tangential derivatives agree as well.
Write
\[
\Gamma_j=\partial_t^j(\gamma_1-\gamma_2),
\qquad M_j=\partial_t^{j+1}(u_1-u_2).
\]
Differentiate the nonlinear equation $j-1$ times in $t$ and subtract.
All lower and mixed derivatives cancel, leaving
\begin{equation}\label{eq:jet-triangle}
\gamma\beta M_j+N\Gamma_j=0,
\qquad
\partial_t^j(a_1-a_2)=\frac{r^{p-2}}{\beta}\Gamma_j.
\end{equation}
The unindexed coefficients in \eqref{eq:jet-triangle} are their common boundary values. The second identity follows by differentiating $a=\gamma r^{p-2}$ and substituting the first one.
Fix a nonzero tangential covector $\xi$ at the boundary point, parallel to the metric dual of $T$ if $T\ne0$. In \eqref{eq:p-boundary-symbol}, write the factor in parentheses as
\[
(p-1)|\xi|_g^2+
\frac{p-2}{r^2}\bigl((T\cdot\xi)^2-|T|_g^2|\xi|_g^2\bigr).
\]
The numerator of the correction vanishes at the boundary point and has matching normal derivatives through order $j$. The normal derivatives of $r$ through order $j-1$ also match. Holding the coordinate components of $\xi$ fixed when differentiating therefore gives
\begin{equation}\label{eq:jet-nonzero}
\partial_t^j(\kappa_1-\kappa_2)
=\mu\sqrt{p-1}\,|\xi|_g\frac{r^{p-2}}{\beta}\Gamma_j.
\end{equation}
The left side vanishes by equality of the complete symbols and \eqref{eq:symbol-top-jet}.
The multiplier on the right is strictly positive; hence $\Gamma_j=M_j=0$.
This completes the induction.
All metric and density derivatives are known Euclidean quantities, so the argument applies to an arbitrary smooth boundary patch.

We identify the second energy response with a quadratic trace form in each range of $p$.
The resulting source operators supply symmetric local Green kernels on the noncritical components attached to the boundary.

For $p>2$, the second directional energy response defines a quadratic boundary form even when the background has interior critical points.

Let $D$ be a smooth bounded connected domain and let $\gamma\in C^\infty(\overline D)$ satisfy $\min_{\overline D}\gamma>0$.
Let $u\in C^{1,\alpha}(\overline D)$ solve the weighted $p$-Laplace equation with smooth boundary value $f$.
Assume that $|\nabla u|>0$ on an open collar of the entire boundary.
Put
\[
a=\nabla u,\qquad \Phi(\xi)=\frac{|\xi|^p}{p},\qquad
A=\gamma D^2\Phi(a),
\]
where $A=0$ at $a=0$.
Thus $A$ is bounded, symmetric, and nonnegative.
Let $C$ be any connected component of $\{|a|>0\}$ meeting the boundary collar, with a fixed collar patch as an anchor.
On $C$, the coefficient $A$ and the solution $u$ are smooth, and $A$ is locally uniformly elliptic.

It is convenient to define the energy space as a space of vector fields:
\[
\mathcal H_A^0=
\overline{\{A^{1/2}\nabla v:v\in C_c^\infty(D)\}}^{L^2(D;\R^n)}.
\]
The completion identifies gradients that differ by zero energy.
For every $K\subset C$ with compact closure in $C$, an anchored local Poincar\'e estimate gives a constant $c_K$ such that
\begin{equation}\label{eq:anchored-local-poincare}
\|v\|_{H^1(K)}\le c_K\|A^{1/2}\nabla v\|_{L^2(D)},
\qquad v\in C_c^\infty(D).
\end{equation}
Indeed, the ordinary boundary Poincar\'e inequality proves this estimate on a smaller anchor patch.
A finite chain of overlapping balls contained in $C$ propagates the estimate to $K$, using local uniform ellipticity and the ordinary Poincar\'e inequality on each ball.
For each $z\in\mathcal H_A^0$, denote the resulting potential in $H^1_{\mathrm{loc}}(C)$ by $v_z$. It has zero trace on the anchor patch and $A^{1/2}\nabla v_z=z$ locally in $C$.
The same argument applies simultaneously to finitely many anchored components.

For $h\in C^\infty(\partial D)$, choose a smooth extension $\eta_h$ supported in the noncritical collar, and set
\[
\mathcal A_h=A^{1/2}\nabla\eta_h+\mathcal H_A^0,
\qquad
\mathcal Q_A(h)=\min_{z\in\mathcal A_h}\|z\|_{L^2(D)}^2.
\]
The affine space and the minimum are independent of the extension: the difference of two smooth extensions with the same trace belongs to $H^1_0(D)$, and smooth density, together with boundedness of $A$, places its weighted gradient in $\mathcal H_A^0$.
The Hilbert projection theorem identifies the minimizer with the orthogonal projection of $A^{1/2}\nabla\eta_h$ onto $(\mathcal H_A^0)^\perp$.
In particular, $\mathcal Q_A$ is a quadratic form.
The local potential of the minimizer $z_h$ is, explicitly, $v_h=\eta_h+v_{z_h-A^{1/2}\nabla\eta_h}$.
It has boundary value $h$ in the collar and satisfies $\operatorname{div}(A\nabla v_h)=0$ in every anchored component.

\begin{proposition}
\label{prop:degenerate-second-variation}
Under the assumptions above,
\begin{equation}\label{eq:degenerate-energy-hessian}
\lim_{t\to0}\frac{2}{t^2}
\left(E_\gamma(f+th)-E_\gamma(f)
-t\langle\Lambda^p_\gamma(f),h\rangle\right)
=\mathcal Q_A(h).
\end{equation}
Moreover, for $w_t=(u_{f+th}-u_f)/t$, the weighted gradients $A^{1/2}\nabla w_t$ converge weakly in $L^2(D;\R^n)$ to the minimizer $z_h$.
The quotients $w_t$ converge to $v_h$ in every local smooth norm on compact subsets of each anchored noncritical component, as well as on smaller noncritical collar patches.
Their boundary flux derivatives there converge to $A\nabla v_h\cdot\nu$.
\end{proposition}

\begin{proof}
Let $u_t$ have boundary value $f+th$ and put $w_t=(u_t-u)/t$.
For a physical function $v\in\eta_h+W^{1,p}_0(D)$, define
\[
Q_t(v)=\int_D F_t(x,\nabla v)\,dx,
\qquad
F_t(x,\zeta)=\frac{\gamma(x)}{t^2}
\bigl(\Phi(a+t\zeta)-\Phi(a)-tD\Phi(a)\cdot\zeta\bigr).
\]
The weak equation for $u$ makes the subtracted linear term independent of the interior extension of $h$.
Consequently, $w_t$ minimizes $Q_t$ over this physical affine space, and its minimum is the expression in parentheses in \eqref{eq:degenerate-energy-hessian}, divided by $t^2$.

The standard vector inequalities for $|\xi|^{p-2}\xi$~\cite[Chapter~12]{Lindqvist} give
\begin{equation}\label{eq:degenerate-bregman-coercivity}
F_t(x,\zeta)\ge c_p\,\zeta\cdot A(x)\zeta.
\end{equation}
The smooth competitor $\eta_h$ has bounded $Q_t$ as $t\to0$.
It follows that $A^{1/2}\nabla w_t$ is bounded in $L^2$ and belongs to $\mathcal A_h$.
Here $W^{1,p}_0$ is approximable by $C_c^\infty$ in $W^{1,p}$, and $p>2$, boundedness of $D$, and boundedness of $A$ imply convergence of the weighted gradients in $L^2$.
Choose $t_k\to0$ with $Q_{t_k}(w_{t_k})\to\liminf_{t\to0}Q_t(w_t)$.
After passing to a subsequence, $A^{1/2}\nabla w_{t_k}$ converges weakly to some $z\in\mathcal A_h$.

For the lower bound, let $w=\eta_h+\varphi$, with $\varphi\in C_c^\infty(D)$, and apply Fenchel's inequality with the dual vector $A\nabla w$.
The conjugate of $F_t(x,\cdot)$ satisfies
\[
F_t^*(x,A\nabla w)\longrightarrow
\frac{1}{2}\nabla w\cdot A\nabla w,
\qquad
0\le F_t^*(x,A\nabla w)
\le C_p\nabla w\cdot A\nabla w.
\]
At $a\ne0$, the limit is the ordinary second-order Legendre expansion.
At $a=0$, both the dual vector and its conjugate value are zero.
The upper bound follows directly by taking the conjugate of \eqref{eq:degenerate-bregman-coercivity}.
Dominated convergence and weak convergence along this subsequence give
\[
\lim_{k\to\infty}Q_{t_k}(w_{t_k})
\ge \langle z,A^{1/2}\nabla w\rangle
-\frac{1}{2}\|A^{1/2}\nabla w\|_2^2.
\]
The energy gradients of these affine smooth functions are dense in $\mathcal A_h$.
Taking the supremum over $w$ gives $\liminf_{t\to0}Q_t(w_t)\ge\tfrac12\|z\|_2^2\ge\tfrac12\mathcal Q_A(h)$.
The affine extension in the test recovers the full affine energy norm; zero-boundary tests would retain only its projection onto $\mathcal H_A^0$.

For every fixed smooth affine competitor $w$, Taylor's formula and
\[
F_t(x,\nabla w)\le
C_p\gamma\bigl(|a|^{p-2}|\nabla w|^2
+|t|^{p-2}|\nabla w|^p\bigr)
\]
give $Q_t(w)\to\tfrac12\|A^{1/2}\nabla w\|_2^2$.
Approximate the quadratic minimizer by such competitors, first choose the competitor and then let $t\to0$, to obtain
\[
\limsup_{t\to0}\min Q_t\le\frac{1}{2}\mathcal Q_A(h).
\]
The bounds prove \eqref{eq:degenerate-energy-hessian}. The same Fenchel estimate shows that each weak limit of the weighted gradients minimizes the quadratic energy. Uniqueness gives weak convergence of the full family to $z_h$.

Finally, comparison gives $\|w_t\|_\infty\le\|h\|_\infty$.
Uniform boundary regularity and uniqueness imply $u_t\to u$ in $C^1(\overline D)$.
On smaller noncritical patches, the exact secant matrices converge smoothly to $A$ and are uniformly elliptic.
Local interior and boundary estimates~\cite[Chapters~6, 8]{GT} give smooth convergence of $w_t$ to $v_h$, and hence convergence of the conormal derivatives.
\end{proof}

Polarization of $\mathcal Q_A$ defines a symmetric boundary operator $\mathcal L_A$.
For smooth inputs it is the conormal derivative of $v_h$ in the collar.
To see this, test the quadratic minimizing equation with a zero-boundary energy vector, and use an extension of the test boundary value supported in the collar.
Ordinary integration by parts there identifies the resulting boundary form with the local flux.
The collar extension estimate also gives $\mathcal L_A:H^{1/2}(\partial D)\to H^{-1/2}(\partial D)$ bounded.
Thus equality of the nonlinear energies near $f$ identifies the symmetric quadratic boundary operator, including when $A$ degenerates in the interior.

For $F\in C_c^\infty(C)$, \eqref{eq:anchored-local-poincare} makes
\[
v\longmapsto\int_C Fv\,dx
\]
a continuous functional on $\mathcal H_A^0$.
The Riesz theorem gives a unique energy vector with local potential $\mathcal G_AF$ satisfying
\[
\int_D (A^{1/2}\nabla\mathcal G_AF)\cdot z\,dx
=\int_C Fv_z\,dx,
\qquad z\in\mathcal H_A^0,
\]
where $v_z$ is the anchored local potential.
In particular, $-\operatorname{div}(A\nabla\mathcal G_AF)=F$ locally in $C$, and its outer boundary trace is zero.
The formula is interpreted in the energy-vector completion; its potential is defined locally on $C$.

This operator is symmetric on compactly supported local sources.
It is continuous from such sources to $H^1_{\mathrm{loc}}(C)$, so the Schwartz kernel theorem~\cite[Section~5.2]{HormanderI} gives a distribution kernel $G_A(x,y)$ on $C\times C$.
The kernel is symmetric and satisfies the local Green equations in both variables.
Elliptic regularity for the sum of the two local operators makes it smooth away from the diagonal.
On a smaller ball, subtract the ordinary zero-Dirichlet Green kernel of a containing ball compactly contained in $C$.
The difference is distributionally harmonic in each variable, including on the diagonal, and the elliptic sum makes it jointly smooth.
This proves the usual local diagonal singularity.
These local kernel properties hold on the anchored noncritical component.

For $1<p<2$, we define a closed quadratic form that incorporates interior critical points and supplies a symmetric Green kernel on the noncritical component.

Let $1<p<2$ and let $D$ be a smooth bounded domain.
Let $\gamma\in C^\infty(\overline D)$ satisfy $\min_{\overline D}\gamma>0$, and let $u$ solve the weighted $p$-Laplace equation with smooth boundary value $f$.
Assume that $q=\nabla u$ is nonzero in a collar of $\partial D$.
Put $Z=\{q=0\}$ and, on $D\setminus Z$, set
\[
A=\gamma|q|^{p-2}
\left(I+(p-2)\frac{q\otimes q}{|q|^2}\right).
\]
Since $p<2$, the smallest eigenvalue of $A$ on $D\setminus Z$ is $(p-1)\gamma|q|^{p-2}$. The positive minimum of $\gamma$ and boundedness of $q$ give $A\ge c_0I$ there for some $c_0>0$.
Its upper bound may fail near $Z$.
Define
\begin{align*}
\mathcal V_0
=\biggl\{v\in H^1_0(D):\;&\nabla v=0\text{ a.e. on }Z,\\[-2mm]
&a(v,v):=\int_{D\setminus Z}A\nabla v\cdot\nabla v\dd x<\infty
\biggr\}.
\end{align*}
The bilinear form associated with the quadratic energy is
\[
a(v,w)=\int_{D\setminus Z}A\nabla v\cdot\nabla w\dd x
\]
for functions with finite quadratic energy.
For a smooth boundary function $h$, choose a smooth extension $H_h$ supported in a smaller collar on which $|q|$ has a positive lower bound, and put $\mathcal V_h=H_h+\mathcal V_0$.
Different collar extensions give the same affine space.

\begin{proposition}\label{prop:singular-form-hessian}
The space $\mathcal V_0$ is a Hilbert space with inner product $a$, and its inclusion into $H^1_0(D)$ is continuous.
There is a unique minimizer $V_h$ of $a(v,v)$ on $\mathcal V_h$.
Writing
\[
E_\gamma(f)=\frac{1}{p}\int_D\gamma|\nabla u_f|^p\dd x,
\]
one has, for every fixed smooth real $h$,
\begin{equation}\label{eq:singular-second-energy}
\lim_{t\to0}
\frac{2\bigl(E_\gamma(f+th)-E_\gamma(f)
-t\langle\Lambda^p_\gamma(f),h\rangle\bigr)}{t^2}
=a(V_h,V_h).
\end{equation}
The difference quotients $(u_{f+th}-u_f)/t$ converge weakly in $H^1(D)$ to $V_h$ and smoothly on compact subsets of $D\setminus Z$, as well as up to $\partial D$ in a smaller noncritical collar.
On $\partial D$, the difference quotients of the nonlinear flux converge to $A\nabla V_h\cdot\nu$, where $\nu$ is the outer unit normal.
\end{proposition}

\begin{proof}
The lower bound for $A$ and Poincar\'e's inequality give $\|v\|_{H^1(D)}^2\le C a(v,v)$ on $\mathcal V_0$.
If $(v_k)$ is Cauchy in the form norm, it converges in $H^1_0(D)$ to a function $v$, with $\nabla v=0$ a.e.
on $Z$.
On each compact set where $q\ne0$, the $L^2$ limit of $A^{1/2}\nabla v_k$ is $A^{1/2}\nabla v$.
Exhaustion of $D\setminus Z$ identifies the global weighted limit.
Thus $v\in\mathcal V_0$ and $v_k\to v$ in the form norm.
Orthogonal projection in this Hilbert space gives $V_h$, characterized by
\begin{equation}\label{eq:singular-form-harmonic}
a(V_h,w)=0\qquad(w\in\mathcal V_0).
\end{equation}

Set $F_x(\xi)=\gamma(x)|\xi|^p/p$ and $j(x)=D F_x(q(x))$.
For $t\ne0$, introduce the nonnegative convex function
\[
Q_{t,x}(\xi)
=\frac{F_x(q+t\xi)-F_x(q)-t j\cdot\xi}{t^2}.
\]
The quotient $v_t=(u_{f+th}-u_f)/t$ minimizes $\int_DQ_{t,x}(\nabla v)\dd x$ over $W^{1,p}$ functions with trace $h$: the subtracted linear term is fixed by that trace and the weak equation for $u$.
The usual boundary regularity and compactness give $u_{f+th}\to u_f$ in $C^1(\overline D)$ for fixed $h$.
Consequently, both $q$ and $q+t\nabla v_t$ remain in a fixed bounded set.
The vector inequalities for the power function~\cite[Chapter~12]{Lindqvist} then give
\[
Q_{t,x}(\nabla v_t)\ge c|\nabla v_t|^2,
\]
with $c>0$ independent of small $t$.

For every $v\in\mathcal V_h$, the inequality for $1<p<2$ reads
\[
0\le Q_{t,x}(\nabla v)
\le C_p\gamma|q|^{p-2}|\nabla v|^2
\quad\text{on }D\setminus Z.
\]
On $Z$, both sides are interpreted as zero because $\nabla v=0$ there.
Dominated convergence therefore gives
\begin{equation}\label{eq:singular-recovery}
\lim_{t\to0}\int_DQ_{t,x}(\nabla v)\dd x
=\frac{1}{2}a(v,v).
\end{equation}
Using $H_h$ as a competitor bounds the energy of $v_t$, hence its $H^1$ norm.
Choose $t_k\to0$ realizing the lower limit of the minimizing energies. Along a subsequence, $v_{t_k}$ converges weakly in $H^1(D)$ to some $v$ with trace $h$.

For the lower bound, put $p'=p/(p-1)$. The convex conjugate in the variable $\xi$ is
\[
Q_{t,x}^*(z)
=\frac{F_x^*(j+tz)-F_x^*(j)-tq\cdot z}{t^2},
\qquad
F_x^*(z)=\frac{\gamma^{-1/(p-1)}}{p'}|z|^{p'}.
\]
Here $p'>2$, so $F_x^*$ is twice continuously differentiable even at zero.
Let $B=D^2F_x^*(j)$; then $B=A^{-1}$ off $Z$ and $B=0$ on $Z$.
For every bounded smooth vector field $z$ with compact support in $D$, dominated convergence and Fenchel's inequality along the subsequence yield
\begin{align*}
\lim_{k\to\infty}\int_DQ_{t_k,x}(\nabla v_{t_k})\dd x
&\ge\int_D\left(z\cdot\nabla v-\frac{1}{2}z\cdot Bz\right)\dd x.
\end{align*}
Taking the supremum over these test fields gives $\tfrac12a(v,v)$, with value $+\infty$ if $\nabla v$ is nonzero on a subset of $Z$ of positive measure or if the weighted integral diverges.
This follows by truncating the pointwise optimizing fields and approximating them in $L^2$; $B$ is bounded on $D$.
By the choice of $t_k$, it follows that $v\in\mathcal V_h$ and
\[
\frac{1}{2}a(V_h,V_h)\le\frac{1}{2}a(v,v)
\le\liminf_{t\to0}\int_DQ_{t,x}(\nabla v_t)\dd x.
\]
Testing with $V_h$ in \eqref{eq:singular-recovery} gives the matching upper bound. The same Fenchel estimate shows that each weak limit of $v_t$ belongs to $\mathcal V_h$ and minimizes $a(v,v)$. Uniqueness gives weak convergence of the full family.
The energy difference in \eqref{eq:singular-second-energy} is exactly $t^2\int_DQ_{t,x}(\nabla v_t)\dd x$.

Finally, comparison with constant translates gives $\|v_t\|_\infty\le\|h\|_\infty$.
On each noncritical interior patch and on a fixed collar of $\partial D$, the segment from $q$ to $\nabla u_{f+th}$ stays away from zero for small $|t|$ by $C^1$ convergence.
Uniform ellipticity, boundary regularity with the smooth data $f+th$, and Schauder bootstrapping give smooth convergence of $u_{f+th}$ to $u_f$ on smaller patches, up to the true boundary~\cite[Chapter~6]{GT}.
The difference quotient solves
\[
\diver(A_t\nabla v_t)=0,\qquad
A_t=\gamma\int_0^1 DJ\bigl(q+s(\nabla u_{f+th}-q)\bigr)\dd s.
\]
On boundary patches the trace is $v_t=h$ on $\partial D$. The matrices $A_t$ are uniformly elliptic and converge smoothly to $A$ on these patches.
Interior and boundary Schauder estimates with the bound on $v_t$ and the fixed trace $h$ give compactness in each fixed smooth norm on still smaller patches.
Each limit is $V_h$ by weak $H^1(D)$ convergence.
The difference quotient of the normal flux is $A_t\nabla v_t\cdot\nu$, which converges to $A\nabla V_h\cdot\nu$ on $\partial D$.
\end{proof}

Define the quadratic-form boundary operator by
\[
\langle\mathcal D_Ah,k\rangle=a(V_h,V_k)=a(V_h,H_k).
\]
The last equality follows from \eqref{eq:singular-form-harmonic} since $V_k-H_k\in\mathcal V_0$.
The same variational identity gives $\diver(A\nabla V_h)=0$ in the collar.
For smooth $h,k$, integrate by parts there using the collar-supported lifting $H_k$ to obtain
\[
a(V_h,H_k)=\int_{\partial D} k\,A\nabla V_h\cdot\nu\,\mathrm dS.
\]
Thus the symmetric operator $\mathcal D_A$ is the linear conormal trace on smooth inputs.
Collar-supported trace extensions give $a(V_h,V_h)\le C\|h\|_{H^{1/2}(\partial D)}^2$, so $\mathcal D_A:H^{1/2}(\partial D)\to H^{-1/2}(\partial D)$ is bounded.
If $E_\gamma$ agrees near $f$ with a boundary energy that is twice differentiable there and has Hessian $\mathcal D_{A_0}$ for a smooth uniformly elliptic matrix $A_0$, then \eqref{eq:singular-second-energy} and polarization imply $\mathcal D_A=\mathcal D_{A_0}$.

\begin{lemma}
\label{lem:singular-green}
Let $C$ be a connected component of $D\setminus Z$ that meets the outer noncritical collar.
For $g\in L^2(D)$, the equation
\[
a(Tg,w)=\int_Dgw\dd x\qquad(w\in\mathcal V_0)
\]
defines a bounded operator $T:L^2(D)\to H^1_0(D)$.
Its distribution kernel $G$ is symmetric.
On $C\times C$ it satisfies $-\diver_x(A(x)\nabla_xG(x,y))=\delta_y$, is smooth off the diagonal, and has the usual local elliptic Green singularity.
\end{lemma}

\begin{proof}
Coercivity and the Riesz theorem give $T$.
Symmetry follows from
\[
\int_D g_1Tg_2\dd x=a(Tg_1,Tg_2)=\int_D g_2Tg_1\dd x.
\]
Test functions supported in $C$ belong to $\mathcal V_0$, so the distributional equation holds there.
Local elliptic regularity in both variables gives smoothness off the diagonal; a local parametrix gives the diagonal singularity.
These are local assertions on compact subsets of $C$, where $A$ is smooth and uniformly elliptic.
\end{proof}

The explicit form domain includes the zero-gradient constraint on the critical set.
Its closedness supplies the Hilbert-space realization used in the Green-kernel construction.
Section~\ref{sec:global-proof} compares the exterior kernels for both realizations.

\section{Local metric continuation from fundamental kernels}

\label{sec:local-extension}
% Adapted from OpenAI math, September 24, 2026, Sections 3--6.
% Source attribution: ibvp_p_Laplace_source_attribution.txt; source license: Apache-2.0.
% License copy: ibvp_p_Laplace_OPENAI_MATH_LICENSE.txt.
Following~\cite[Sections~3--6]{OAILocal}, we use the local Green kernels from Section~\ref{sec:preliminaries} to continue a mixed kernel at fixed separation from the diagonal and then to shrinking spheres. Green's formula and unique continuation give exact affine reproduction. A uniform density bound controls the Taylor remainder at order $r^2$ in a weighted $L^2$ estimate, with $r$ the sphere radius. The spanning harmonic Hessians then determine the metric across the interface.

\begin{theorem}\label{le:thm:extension}
Let $n\ge3$, and let $g_1,g_2$ be smooth positive definite metrics on a neighbourhood $U$ of $0\in\R^n$.
Use the convention $\Delta_{g_j}=\operatorname{div}_{g_j}\nabla^{g_j}$ and suppose the coordinate functions are harmonic for both metrics.
Let $G_j$ be symmetric distribution kernels on $U\times U$, smooth off the diagonal, satisfying
\[
-\Delta_{g_j,x}G_j(x,y)=\delta_y^{g_j}(x),\qquad
-\Delta_{g_j,y}G_j(x,y)=\delta_x^{g_j}(y)
\]
locally, with the usual local Green singularity.
In particular, after restricting $U$, $|G_j(x,y)|\le C|x-y|^{2-n}$ near the diagonal.
Let $W\subset U$ contain one side of a smooth hypersurface through $0$, and assume
\[
g_1=g_2\text{ on }W,\qquad
G_1=G_2\text{ on }(W\times W)\setminus\{x=y\}.
\]
Suppose finitely many smooth pairs $(u_1^a,u_2^a)$ are respectively $g_j$-harmonic, agree on $W$, and satisfy
\[
\operatorname{span}\{D^2u_1^a(0):a\}
=\{H\in\operatorname{Sym}^2(\R^n):g_1^{ij}(0)H_{ij}=0\}.
\]
Then $g_1=g_2$ on a neighbourhood of $0$.
\end{theorem}

\begin{proof}
OpenAI's local extension theorem~\cite[Theorem~3.1]{OAILocal} is stated for Dirichlet Green kernels on compact manifolds. We verify the local kernel properties used in its continuation argument.

We may restrict $W$ to the open known side near $0$. Make a common linear change of harmonic coordinates so that $g_1(0)=g_2(0)=I$ and this side is below a graph tangent to $\{x_n=0\}$. For $\lambda>0$ set
\[
g_{j,\lambda}(z)=g_j(\lambda z),\quad
G_{j,\lambda}(x,y)=\lambda^{n-2}G_j(\lambda x,\lambda y),\quad
W_\lambda=\lambda^{-1}W.
\]
Write $u_{j,\lambda}^a(z)=u_j^a(\lambda z)$. Each fixed bounded coordinate set lies within the dilated patch for sufficiently small $\lambda$. On such sets the metrics converge smoothly to $I$, and every compact subset of $\{x_n<0\}$ is contained in $W_\lambda$ for sufficiently small $\lambda$. For a test function $\phi$ in the dilated patch, the change of variables $z=\lambda x$ in the weak kernel equation gives
\[
\int \big\langle\mathrm d_x G_{j,\lambda}(x,y),\mathrm d\phi(x)\big\rangle_{g_{j,\lambda}}\,\dd V_{g_{j,\lambda}}(x)=\phi(y).
\]
The kernel factor $\lambda^{n-2}$ and the two derivative factors cancel the volume factor $\lambda^{-n}$. Thus the point source has unit mass relative to the metric volume. The same normalization holds in $y$.

Off the diagonal, define the mixed kernel $\mathcal G$ by $G_{1,\lambda}$ when $y\in W_\lambda$ and by $G_{2,\lambda}$ when $x\in W_\lambda$. The two definitions agree on the overlap. On the whole cross we have
\[
\Delta_{g_{1,\lambda},x}\mathcal G=0,\qquad
\Delta_{g_{2,\lambda},y}\mathcal G=0.
\]
On fixed bounded sets with $|x-y|\ge d>0$, the singularity estimate gives $|G_{j,\lambda}(x,y)|\le C|x-y|^{2-n}$. Interior estimates for the sum of the two same-metric operators on each original kernel give uniform $C^m$ bounds on compact subsets at fixed positive separation, for every fixed $m$.

We apply the local construction in~\cite[Proposition~3.5]{OAILocal}. Its inputs are the two homogeneous equations and uniformly bounded data on compatible, separated compact pieces of the cross. The product extension criterion continues the solution across each surface, and the cylinder lemma identifies the local extensions on overlaps~\cite[Lemma~3.2, Proposition~3.3 and Lemma~3.4]{OAILocal}. For fixed $B,d>0$, this gives a solution of both equations near $\{|x|,|y|\le B,\ |x-y|\ge d\}$ with uniform $C^m$ bounds. The coordinate regions and positive separation margins are fixed before taking $\lambda$ small.

To identify the continuation with the full cross, repeat the construction with $0<d'<d$ and $B'>B+d'$. Choose $B'$ large enough that, for every $|y|\le B$, the connected slice $B(0,B')\setminus\overline{B(y,d')}$ contains a fixed open ball whose closure lies in $\{x_n<-\kappa\}$ for some $\kappa>0$. This ball is in $W_\lambda$ for small $\lambda$. By~\cite[Proposition~3.5]{OAILocal}, the continuation equals $G_{2,\lambda}$ on this ball. If $y\in W_\lambda$, then $G_{2,\lambda}=G_{1,\lambda}$ there. Both the continuation and $G_{1,\lambda}$ solve the first equation on the connected slice, so unique continuation identifies them on that slice. Interchanging the variables identifies the other piece. This extension supplies the starting and cutoff data for the shrinking spheres.

Take $Y=\{|y'|\le1,\ -1\le y_n\le1\}$ and $t_0(y)=y_n+|y'|^2$. With a sufficiently large fixed $L$, put
\[
\gamma_\lambda=e^{-2Lt_0}g_{1,\lambda},\qquad
Q_\lambda=\frac{n g_{2,\lambda}^{-1}}{\tr(\gamma_\lambda g_{2,\lambda}^{-1})},
\qquad h_\lambda=Q_\lambda-\gamma_\lambda^{-1},\qquad
t(y)=\int_{1/8}^{t_0(y)}e^{-2Ls}\dd s.
\]
At fixed $\lambda$ write $\gamma,Q,h$ for these tensors and put $H_\lambda=\sum_{|\alpha|\le8}|\partial^\alpha h_\lambda|$. Then $\tr(\gamma h)=0$ and $h_\lambda\to0$ in each fixed smooth norm. The conformal Hessian formula gives $\Hess_\gamma t\le-c\gamma$ and $|\mathrm dt|_\gamma$ is bounded away from zero. The scaling and cutoff construction in~\cite[Sections~4.1--4.2]{OAILocal} uses these properties and $t(0)<0$. In the common harmonic coordinates the normalized scalar operators are
\begin{equation}\label{le:eq:actual-normalized-operators}
\mathcal L_1=e^{2Lt_0}\Delta_{g_{1,\lambda}}
=\gamma^{ab}\partial_a\partial_b,\qquad
\mathcal L_2=\frac{n\Delta_{g_{2,\lambda}}}{\tr(\gamma g_{2,\lambda}^{-1})}
=Q^{ab}\partial_a\partial_b.
\end{equation}

Put $D_*=10+n/2$ and $\eta=1/(2D_*)$. Fix an integer $P>2D_*$ large enough for the geometric and spectral estimates, and fix $m\ge\lceil10+3D_*\rceil$. For $0<\delta\le1$ define
\[
r_\delta(y)=R_*\bigl(\delta\log(1+e^{t(y)/\delta})\bigr)^P,
\qquad \beta_\delta=|\mathrm d\log r_\delta|_\gamma .
\]
By~\cite[Lemma~4.1]{OAILocal}, $\beta_\delta\ge cP$, $\Hess_\gamma\log r_\delta\le-c\beta_\delta\gamma$, and $|\partial^j\log r_\delta|\le C_j\beta_\delta^j$ with $c,C_j$ independent of $P$. Choose the smallness constant $\eps>0$ after fixing $P$ and then take $R_*>0$ so that $r_\delta\beta_\delta^2\le\eps$ and the balls are normal. The radii increase with $\delta$ and tend to zero where $t<0$.

Choose $t_b>0$ with $3t_b<\int_{1/8}^{1/4}e^{-2Ls}\dd s$. Set
\[
K=\{y\in Y:y_n\ge-1/2,\ t(y)\le2t_b\}.
\]
Choose $\chi\in C_c^\infty(Y^\circ)$ equal to one on a neighbourhood of $K$, with $\supp(\mathrm d\chi)\subset\{y_n<-1/4\}\cup\{t>t_b\}$, as in~\cite[Section~4.2]{OAILocal}. By decreasing $R_*$ we ensure that the coordinate displacement in each ball is less than $1/8$. For small $\lambda$, every ball with centre $y_n<-1/4$ is then in $W_\lambda$.

Suppose for the moment that $H_\lambda\le\eps r_\delta$ on $Y$. Monotonicity of the radii gives this bound at every intermediate radius $r_{\delta'}$ for $\delta\le\delta'\le1$. The initial spheres at $\delta'=1$ and the spheres over $\{t>t_b\}$ have radii bounded below independently of $\delta$, so the fixed-separation construction supplies their data. The upper end $y_n=1$ and the part of the lateral boundary with $y_n\ge-1/4$ lie in $\{t>t_b\}$. The lower end $y_n=-1$ and the remaining lateral boundary lie in $\{y_n<-1/4\}$, where the original cross supplies the kernel. The two prescriptions agree on their overlap.

These data and the strict geometric criterion for $\gamma$, $Q$ and the stated radius profile give the continuation in~\cite[Proposition~4.2]{OAILocal}. For each $\delta>0$ satisfying the temporary smallness bound, the continued $\mathcal G$ is smooth near the moving spheres, satisfies both homogeneous equations there and agrees with the prescribed kernels where their domains overlap. We next estimate the density of its flux uniformly as the radius shrinks.

Write \(r=r_\delta\), \(f=\log r\), and \(\beta=\beta_\delta\) at the fixed
admissible \(\delta\). Use a smooth \(\gamma\)-orthonormal frame
\(e_i=e_i^a\partial_a\) with dual coframe \(\vartheta^i_a\,\dd y^a\).
Let \(\Sph_y\) be the \(\gamma\)-unit sphere at \(y\) with probability
measure \(\dd\sigma_y\), and let \(S_\gamma Y\) denote the unit sphere
bundle over \(Y\). Write \(\nabla_i\) for differentiation along
\(e_i\) with the sphere variable parallel transported by \(\gamma\).
The norm \(\|\cdot\|\) uses \(\dd V_\gamma\,\dd\sigma_y\).

For \(\Phi_y(\omega)=\exp_y^\gamma(r(y)\omega)\), write
\(\mathcal E_yu=u\circ\Phi_y\). Define \(C_i\) on a sphere trace by
solving the \(\mathcal L_1\)-Dirichlet problem in the ball and
differentiating that solution in the velocity of the moving point
\(\Phi_y(\omega)\) along the horizontal lift of \(e_i\). For a fixed
\(\mathcal L_1\)-harmonic function near the closed ball, the chain rule
gives
\begin{equation}\label{le:eq:exact-centre}
\nabla_i(\mathcal E_\bullet u)(y,\cdot)=C_i\mathcal E_yu.
\end{equation}
Pulling back \(\mathcal L_1\) by \(z\mapsto\exp_y^\gamma(rz)\) and
multiplying it by \(r^2\) gives principal coefficients
\(\delta^{ij}+O(r^2)\) and a first-order coefficient of size \(O(r)\).
The coefficients form a smooth, uniformly elliptic family down to
\(r=0\), since \(\gamma^{-1}\) is the normalized first principal
matrix and the coordinate drift is smooth. This is the local
Dirichlet problem in \cite[Lemma~5.1]{OAILocal}. In particular, its
radial trace has the expansion in \cite[Eq.~(5.6)]{OAILocal}. The
moving-centre expansion in the same lemma is
\[
 C_i^*=r^{-1}A_i^*+(e_i f)B+E_i+F_i,\qquad
 E_i\in r\Psi^1,\quad F_i\in\Psi^0.
\]
Here \(A_i\) and \(B\) are the direction-\(e_i\) and radial traces of
the Euclidean harmonic extension on the tangent unit ball.
The star denotes the sphere adjoint, and \(\Psi^m\) is the space of
angular pseudodifferential operators of order \(m\). The symbol
bounds for \(r^{-1}E_i\) and \(F_i\) are uniform, with a factor
\(C_j\beta^j\) allowed for \(j\le6\) base derivatives.

In the common harmonic coordinates
\(\mathcal L_2=Q^{ab}\partial_a\partial_b\). In the frame above its
expression is
\begin{equation}\label{le:eq:frame-drift}
q^{ij}=Q^{ab}\vartheta^i_a\vartheta^j_b,\qquad
b^k=-\vartheta^k_a q^{ij}e_i(e_j^a),\qquad
\mathcal L_2=q^{ij}e_i e_j+b^k e_k.
\end{equation}
Put \(D_i=\nabla_i+C_i^*\). The corresponding operator on sphere
densities is
\begin{equation}\label{le:eq:P}
\mathscr P=r\bigl(q^{ij}D_iD_j+b^kD_k\bigr),
\end{equation}
with ordinary iteration in the frame. To compare it with
\cite[Eq.~(5.5)]{OAILocal}, let \(\omega_{ij}^k\) be the frame
coefficients of \(\nabla^\gamma_{e_i}e_j\). In the covariant
expression the second derivative is \(D_iD_j-\omega_{ij}^kD_k\).
The drift of \(\mathcal L_2\) in its covariant expression has
components \(b^k+q^{ij}\omega_{ij}^k\). These connection terms cancel,
so the resulting operator is exactly \(\mathscr P\). Its coefficient
at \(\partial_a\partial_b\) in base coordinates is the real scalar
\(rQ^{ab}\).

The coordinate profile bounds also control covariant derivatives of
\(f\), by the uniform reference geometry and \(\beta\ge1\). Together
with \(H_\lambda\le\eps r\), they give the hypotheses of
\cite[Lemma~5.1 and Proposition~5.3]{OAILocal}. The weighted
spherical-harmonic estimate of \cite[Lemma~5.2]{OAILocal} enters
Proposition~5.3, which also controls the second-order perturbations.
Since \(\beta\ge 1\), its estimate yields
\begin{equation}\label{le:eq:coercive}
\|\varphi\|\le C\|\mathscr P\varphi\|
\end{equation}
for smooth \(\varphi\) compactly supported in the base with mean
zero on every sphere. Let \(K_\chi=\supp\mathrm d\chi\). The
decomposition in \cite[Eq.~(5.8)]{OAILocal} and its cutoff bound in
\cite[Eq.~(5.27)]{OAILocal} give
\begin{equation}\label{le:eq:cutoff-bound}
\|\mathscr P1\|\le C,\qquad
\|[\mathscr P,\chi]w\|\le C_\chi\left(
  \|w\|_{L^2(K_\chi;H^1(\Sph_y))}
  +\|r\nabla w\|_{L^2(S_\gamma Y|_{K_\chi})}\right),
\end{equation}
where the last norm is on the sphere bundle restricted to \(K_\chi\)
and \(\nabla\) denotes horizontal differentiation. The constants
are uniform in \(\delta\) and in the small dilations \(\lambda\).

For a fixed admissible $\delta$, set $r=r_\delta(y)$. If $u$ is $\mathcal L_1$-harmonic on a neighbourhood of the closed ball, define
\[
T_yu=\int_{\partial B_\gamma(y,r)}
\bigl(\mathcal G(x,y)\partial_{\nu_1}u(x)
-u(x)\partial_{\nu_1,x}\mathcal G(x,y)\bigr)\dd S_1(x),
\]
where $\nu_1$ and $\dd S_1$ are the outer unit normal and surface measure for $g_{1,\lambda}$. The Dirichlet-to-Neumann operator on the ball expresses $\partial_{\nu_1}u$ in terms of its trace. Moving that operator onto the smooth trace of $\mathcal G$ by adjunction and pulling back to $\Sph_y$ gives a smooth density $\psi=\psi_\delta$ with
\[
T_yu=\int_{\Sph_y}\psi(y,\omega)u\bigl(\exp_y^\gamma(r\omega)\bigr)\dd\sigma_y(\omega).
\]
This is the local flux construction in~\cite[Proposition~4.3]{OAILocal}. To see harmonicity in the centre, replace the moving sphere near a fixed centre by a slightly larger fixed surface inside the common domain of $u$ and the continued kernel. Green's identity on the intervening annulus preserves the flux. Applying $\mathcal L_2$ under the fixed integral gives $\mathcal L_2(T_\bullet u)=0$.

For $y_n<-1/4$ the kernel on the integration sphere is $G_{1,\lambda}$. The ball lies in the known region, and the local Green equation in it gives $T_yu=u(y)$ with coefficient one. Equivalently, subtract the Dirichlet kernel of the ball with pole at $y$. The difference is harmonic throughout the ball and contributes zero to the flux. Unique continuation for $\mathcal L_2$ on the connected interior of $Y$ now yields
\[
T_y1=1,\qquad T_yx^i=y^i,\qquad T_yu_{1,\lambda}^a=u_{2,\lambda}^a(y).
\]
The first identity gives unit mass of $\psi$ on each fibre.

Horizontal differentiation of the density representation moves the trace derivative onto $\psi$ by the fibre adjoint. In the notation of the moving trace operator, it gives $e_i(T_\bullet u)=\langle D_i\psi,\mathcal E_yu\rangle_y$ and $e_i e_j(T_\bullet u)=\langle D_iD_j\psi,\mathcal E_yu\rangle_y$, where the pairing uses $\dd\sigma_y$ and the first derivative formula follows from \eqref{le:eq:exact-centre}. Using \eqref{le:eq:frame-drift} and \eqref{le:eq:P} in the second derivative formula shows that $\mathcal L_2(T_\bullet u)=r^{-1}\langle\mathscr P\psi,\mathcal E_yu\rangle_y$. The left side vanishes, so $\mathscr P\psi$ pairs to zero with all traces of functions harmonic near the closed ball. These traces are dense in $C^\infty(\Sph_y)$ by the Dirichlet problems on slightly larger concentric balls, as in~\cite[Lemma~5.1]{OAILocal}. It follows that $\mathscr P\psi=0$.

On the lower part of $\supp(\mathrm d\chi)$, the density is the Poisson kernel for evaluation at the centre of the rescaled unit ball. Its fixed angular norms and first centre and radius derivatives are bounded by the smooth uniformly elliptic Dirichlet construction down to radius zero. The chain rule uses $|\mathrm dr|_\gamma=r\beta_\delta$. On the part where $t>t_b$, the radii are bounded below by $R_*t_b^P$ and their first centre derivatives are uniformly bounded. The fixed-separation kernel estimates and the ball Dirichlet construction give uniform angular and first centre bounds there. In particular $\psi$ in angular $H^1$ and $r\nabla\psi$ in $L^2$ are bounded on the cutoff derivative supports.

Set $\varphi=\chi(\psi-1)$, which has zero fibre mean. Then
\[
\mathscr P\varphi=-\chi\mathscr P1+[\mathscr P,\chi](\psi-1).
\]
Estimate \eqref{le:eq:cutoff-bound} and the bounds on the cutoff supports make the right-hand side uniformly bounded in $L^2$. The coercivity \eqref{le:eq:coercive} then gives
\begin{equation}\label{le:eq:uniform-density}
\|\chi\psi_\delta\|_{L^2(\mathrm dV_\gamma\mathrm d\sigma_y)}\le C
\end{equation}
uniformly in $\delta$ and sufficiently small $\lambda$ under $H_\lambda\le\eps r_\delta$. This verifies the input for the moment argument of~\cite[Lemma~6.1]{OAILocal} for the present local kernels.

The harmonic pairs have common values and first derivatives at the origin. Define
\[
v_{j,\lambda}^a(y)=\lambda^{-2}
\bigl(u_{j,\lambda}^a(y)-u_1^a(0)-\lambda\,\mathrm du_1^a(0)\cdot y\bigr),
\qquad V_\lambda^a=v_{2,\lambda}^a-v_{1,\lambda}^a.
\]
They have uniform fixed $C^m$ bounds by Taylor's theorem, and $D^2v_{1,\lambda}^a$ converges smoothly on $Y$ to $D^2u_1^a(0)$. The flux transfers $v_{1,\lambda}^a$ to $v_{2,\lambda}^a$ because the subtracted affine functions are harmonic in the common coordinates and are reproduced. Applying the flux to the remainder after subtracting the affine Taylor polynomial at $y$ and using \eqref{le:eq:uniform-density} yields
\[
|V_\lambda^a(y)|\le C r_\delta(y)^2\|\psi_\delta(y,\cdot)\|_{L^2(\Sph_y,\mathrm d\sigma_y)},\qquad
\left\|\frac{\chi V_\lambda^a}{r_\delta^2}\right\|_{L^2(Y)}\le C .
\]
Here the remainder is bounded by $Cr_\delta(y)^2$ on the integration sphere.

The normalized harmonic equations give
\[
h^{ij}\partial_{ij}v_{1,\lambda}^a=-Q^{ij}\partial_{ij}V_\lambda^a,\qquad \tr(\gamma h)=0.
\]
For a symmetric matrix $M$, define
\[
\mathscr A_\lambda(y)M
=\bigl((M^{ij}\partial_{ij}v_{1,\lambda}^a(y))_a,\ \tr(\gamma_\lambda(y)M)\bigr).
\]
Use the Frobenius inner product on symmetric matrices and the Euclidean inner product on the range space. At $\lambda=0$ the limiting Hessians span the trace-free hyperplane, so their common annihilator consists of multiples of $I$. The trace component is nonzero on $I$ because $\gamma_0=e^{-2Lt_0}I$. Thus $\mathscr A_0(y)$ is injective and its smallest singular value has a positive lower bound on $Y$. The convergence $\mathscr A_\lambda\to\mathscr A_0$ in $C^8(Y)$ preserves this lower bound up to a fixed factor for small $\lambda$. The left inverse $(\mathscr A_\lambda^*\mathscr A_\lambda)^{-1}\mathscr A_\lambda^*$ is therefore bounded uniformly in $C^8(Y)$. Applying it to the preceding equations and differentiating up to order eight gives
\[
H_\lambda(y)\le C\sum_a\sum_{|\alpha|\le10}|\partial^\alpha V_\lambda^a(y)|.
\]

Apply the finite-order interpolation estimate in~\cite[Lemma~6.2]{OAILocal} with the fixed order $m$. At $y\in K$ with $r=r_\delta(y)$ small, use the coordinate ball of radius $r^\eta$. The uniform Lipschitz bound for $r_\delta^{1/P}$ makes the radii comparable to $r$ there, since $r^{\eta-1/P}\to0$. The ball lies where $\chi=1$, so the weighted bound gives $\|V_\lambda^a\|_{L^2}\le Cr^2$ on this ball. For $j\le10$ interpolation bounds the derivatives of order $j$ by
\[
C\bigl(r^{2-\eta(j+n/2)}+r^{\eta(m-j)}\bigr)\le Cr^{3/2}.
\]
This gives the improvement of~\cite[Lemma~6.3]{OAILocal} for the present kernels. We have $H_\lambda(y)\le Cr_\delta(y)^{3/2}$ on $K$ for $r_\delta(y)<\rho_0$, with $C,\rho_0$ independent of admissible $\delta$ and sufficiently small $\lambda$.

Fix $\rho\in(0,\rho_0)$ so that $C\rho^{1/2}\le\eps/2$. Outside $K$, either $y_n<-1/2$, where $h_\lambda=0$, or $t>2t_b$, where $r_\delta\ge R_*(2t_b)^P$. All the preceding constants and positive separation ranges are now fixed. Choose one $\lambda$ so small that
\[
\sup_Y H_\lambda\le\frac{\eps}{2}\min\bigl(\rho,R_*(2t_b)^P,\min_Y r_1\bigr).
\]
The set of $\delta\in(0,1]$ for which $H_\lambda\le\eps r_\delta$ holds throughout $Y$ contains $1$ and is relatively closed by continuity. At every admissible $\delta$ the small-radius estimate improves the bound to $H_\lambda\le\eps r_\delta/2$ on $K$ where $r_\delta<\rho$. The fixed choice of $\lambda$ gives the same improvement elsewhere. Since $r_\delta$ has a positive minimum on $Y$ at every fixed $\delta>0$, the admissible set is relatively open. It is therefore all of $(0,1]$. Letting $\delta$ tend to zero at this fixed $\lambda$ gives $h_\lambda=0$ near $0$.

It follows that the dilated metrics are conformal near $0$. If $g_{2,\lambda}=e^{2\omega}g_{1,\lambda}$ there, the conformal change formula for the Laplace--Beltrami operator applied to each common harmonic coordinate gives $(n-2)\langle\mathrm d\omega,\mathrm dx^i\rangle_{g_{1,\lambda}}=0$. Thus $\omega$ is constant on a connected neighbourhood of $0$, and agreement on the known side gives $\omega=0$. Undoing the dilation proves the theorem.
\end{proof}

The local kernels supply the finite paired family in Theorem~\ref{le:thm:extension}.
The realization of harmonic jets and the use of interior sources are developed in~\cite[Appendix~A]{LLS}; the following proof gives the corresponding statement directly for a local fundamental kernel.

\begin{lemma}\label{le:lem:green-jets}
Let $L=-\diver(A\nabla)$ be smooth and uniformly elliptic on a ball $U\subset\R^n$, $n\ge2$, and let $G$ be a symmetric local fundamental kernel for $L$ in both variables.
Fix $x_0\in U$ and a nonempty open set $S\subset U\setminus\{x_0\}$ with compact closure in $U\setminus\{x_0\}$.
The two-jets at $x_0$ of $y\mapsto G(s,y)$, $s\in S$, span the entire space of two-jets satisfying $(Lu)(x_0)=0$.
In particular, their first jets span the full first-jet space.
In harmonic coordinates, their Hessians span the trace-free hyperplane determined by $A(x_0)$.
\end{lemma}
\begin{proof}
The two fundamental equations imply local formal self-adjointness: for compactly supported $\phi$, they give $GL^*\phi=\phi$ and $LG=I$, hence $L\phi=L^*\phi$.
Let a distribution $\tau$ supported at $x_0$, of order at most two, annihilate the indicated two-jets.
Choose a ball $B\subset U$ with compact closure in $U$ that contains $x_0$ and $\overline S$, and let $G_B$ denote its zero-Dirichlet Green operator and kernel.
The difference $R=G-G_B$ is jointly smooth on $B\times B$: both fundamental equations cancel, and the elliptic sum of the two operators is homogeneous even on the diagonal.
Define the distribution $v$ on $B$ explicitly by transposition:
\[
\langle v,\phi\rangle
=\langle\tau,G_B\phi\rangle
+\int_B\phi(x)\langle\tau_y,R(x,y)\rangle\dd x,
\qquad\phi\in C_c^\infty(B).
\]
Interior elliptic regularity makes $G_B\phi$ smooth near $x_0$, with the required seminorm bounds in $\phi$, so this definition is continuous in the test-function topology.
By symmetry of the ordinary Dirichlet kernel, it is exactly $v(x)=\langle\tau_y,G(x,y)\rangle$ away from the pole.
Since $G_B L\phi=\phi$ for compactly supported $\phi$ and $L_xR=0$, the transposition formula gives $Lv=\tau$.

The annihilation assumption gives $v=0$ on $S$.
Unique continuation on the connected punctured ball gives $v=0$ on $B\setminus\{x_0\}$.
Thus $v$ is point-supported.
If a nonzero point-supported distribution has order $m$, its image under $L$ has order exactly $m+2$: the highest polynomial in derivatives of the delta distribution is multiplied by the nonzero elliptic principal polynomial, so cannot cancel.
It follows that $v=c\delta_{x_0}$ and $\tau=cL\delta_{x_0}$, or both vanish.
Since $L$ is formally self-adjoint, this is precisely the functional $u\mapsto c(Lu)(x_0)$.
Conversely that functional annihilates all the displayed harmonic functions.
Finite-dimensional duality proves the two-jet assertion.
Every first jet can be completed to a two-jet satisfying the single elliptic equation at $x_0$, so projection gives the first-jet assertion.
In harmonic coordinates there is no first-order term in $L$, so the Hessian assertion follows by projection onto the Hessian components.
\end{proof}

\begin{remark}
If common harmonic coordinates have not yet been chosen, the first-jet part of Lemma~\ref{le:lem:green-jets} supplies finitely many paired kernel functions defining local harmonic coordinate maps.
They agree on the known side and have the same nondegenerate differential at the contact point.
Applying Theorem~\ref{le:thm:extension} in these coordinates gives a local isometry which is the identity on the known side.
This is the coordinate-invariant form needed in the conductivity application.
\end{remark}

\section{Uniqueness from a quadratic boundary response}

\label{sec:global-proof}
Let $n\ge3$ and $1<p<\infty$ with $p\ne2$.
Write $u_{\gamma,f}$ for the solution of \eqref{eq:forward} with coefficient $\gamma$ and boundary value $f$.
For the energy in \eqref{eq:energy}, stationarity gives $DE_\gamma(f)h=\langle\Lambda_\gamma^p(f),h\rangle$.
Define the second directional energy response, when the limit exists, by
\begin{equation}\label{qr:eq:quadratic-response}
Q_{\gamma,f}(h)=\lim_{t\to0}\frac{2}{t^2}
\left(E_\gamma(f+th)-E_\gamma(f)
-t\langle\Lambda_\gamma^p(f),h\rangle\right).
\end{equation}
When the two-sided limit in \eqref{qr:eq:quadratic-response} exists, averaging the quotients at $t$ and $-t$ gives
\[
Q_{\gamma,f}(h)
=\lim_{t\to0}\frac{E_\gamma(f+th)+E_\gamma(f-th)-2E_\gamma(f)}{t^2}.
\]
The symmetric difference uses only the boundary energy.

\begin{theorem}\label{qr:thm:single}
Let $\gamma_1,\gamma_2\in C^\infty(\overline\Omega)$ be positive.
Suppose $f\in C^\infty(\partial\Omega)$ and the reference solution $u_1=u_{\gamma_1,f}$ satisfies $|\nabla u_1|>0$ on $\overline\Omega$.
Assume that $Q_{\gamma_2,f}(h)$ in \eqref{qr:eq:quadratic-response} exists for every smooth real $h$ and
\[
Q_{\gamma_2,f}(h)=Q_{\gamma_1,f}(h)
\qquad(h\in C^\infty(\partial\Omega)).
\]
Then $\gamma_1=\gamma_2$ in $\Omega$.
\end{theorem}

We recover the boundary jets from homogeneity and the quadratic response, then apply Theorem~\ref{le:thm:extension} to the associated local kernels.
Proposition~\ref{thm:noncritical} supplies the reference input when the full nonlinear map is given.

\begin{lemma}\label{qr:lem:Euler}
Suppose $Q_{\gamma,f}$ in \eqref{qr:eq:quadratic-response} is a quadratic form. Write $Q=Q_{\gamma,f}$ and $B$ for its polarization. Then
\[
B(f,h)=(p-1)\langle\Lambda_\gamma^p(f),h\rangle.
\]
\end{lemma}
\begin{proof}
Write $E=E_\gamma$. By homogeneity, $E(cf)=c^pE(f)$ for $c>0$. For fixed $s\in\R$ and small $t$ with $1+st>0$,
\[
E(f+t(h+s f))=(1+st)^p
E\left(f+\frac{t}{1+st}h\right).
\]
The second-order expansion in the fixed direction $h$, together with $DE(f)f=pE(f)$, gives
\[
Q(h+s f)=Q(h)+2s(p-1)DE(f)h+s^2p(p-1)E(f).
\]
Polarization gives the assertion using the second expansion in each fixed direction.
\end{proof}

The uniformly elliptic implicit-function theorem gives smooth dependence of the reference solution, and hence of its energy, on the boundary value near $f$ in H\"older spaces; see also~\cite[Proposition~2.3]{CF}.
Its second response is therefore quadratic.
The assumed equality gives the same quadratic response for the comparison coefficient.
Lemma \ref{qr:lem:Euler} therefore yields equality of the original fluxes at $f$.
At each boundary point, either the common tangential gradient of $f$ is nonzero, or the nonzero gradient of the reference solution is purely normal and its flux is nonzero.
In the latter case equality of fluxes also forces the comparison normal derivative to be nonzero.
Thus $\nabla u_2\ne0$ everywhere on the boundary.
Boundary $C^{1,\alpha}$ regularity and compactness give a full noncritical collar.
Both solutions are smooth there by nondegenerate elliptic regularity.

\begin{lemma}\label{qr:lem:jets}
In this collar, equality of the quadratic responses and of the flux at $f$ implies that the boundary jets of $(\gamma_1,u_1)$ and $(\gamma_2,u_2)$ agree.
\end{lemma}
\begin{proof}
By Propositions~\ref{prop:degenerate-second-variation} and~\ref{prop:singular-form-hessian}, polarization of the quadratic responses gives the same boundary form for the two backgrounds.
On the noncritical collar the form potentials are the limits of the difference quotients up to the boundary, and the polarized forms give their conormal traces.
Thus these conormal traces agree for each smooth input $h$. The comparison bound for the difference quotients passes to the form potentials.
Extend each collar matrix $A_j$ to a smooth uniformly positive matrix on $\overline\Omega$, with ordinary linear DN map $B_j$.
For each $j$, the difference between the form potential and the corresponding auxiliary harmonic extension has zero boundary trace and supremum at most $2\|h\|_\infty$.
Homogeneous boundary estimates therefore give \eqref{eq:smoothing-one-side} for $\chi(B_1-B_2)h$.
The same self-adjointness argument used there makes $\chi(B_1-B_2)\chi$ smoothing.
Their complete local symbols agree.

Only this symbol equality and equality of the original flux are used in \eqref{eq:parallel-symbol}--\eqref{eq:jet-nonzero}.
That calculation applies to arbitrary noncritical boundary inputs. At points where $\nabla_{\tan} f$ is nonzero, choose $\xi$ parallel to its metric dual. Elsewhere, choose any nonzero tangential covector.
It first recovers $a=\gamma|\nabla u|^{p-2}$ and the normal derivative of $u$, and then determines every higher normal jet by the nonzero coefficient in \eqref{eq:jet-nonzero}.
Tangential differentiation gives all mixed jets.
Thus the quadratic response and base flux at this input determine the required boundary jets.
\end{proof}

Write $\Sigma=\partial\Omega$ and denote the interior trace minimum for $A_j$ by $\mathcal Q_j$.
A bounded $H^{1/2}(\Sigma)$ trace lifting supported in an elliptic collar gives
$\mathcal Q_j(h)\le C\|h\|_{H^{1/2}(\Sigma)}^2$ in both form realizations.
Conversely, the trace theorem and the Poincar\'e inequality with boundary term on each inner collar give
\[
 \|h\|_{H^{1/2}(\Sigma)}^2
 \le C\bigl(\mathcal Q_j(h)+\|h\|_{L^2(\Sigma)}^2\bigr).
\]
Indeed these inequalities apply to any admissible potential of trace $h$ in the collar.
For $p>2$, a sequence with fixed trace approaching the minimizing energy vector converges in $H^1$ on each collar by ellipticity and the zero-trace Poincar\'e inequality for its differences.
Thus the trace forms are closed on $L^2(\Sigma)$ with domain $H^{1/2}(\Sigma)$.
In each realization the minimum for an $H^{1/2}$ trace is obtained by adding its collar lifting to the zero-trace space and minimizing the energy there.

\begin{proposition}
\label{qr:prop:glue}
Let $D$ be a smooth bounded domain containing $\overline\Omega$, and let $E=D\setminus\overline\Omega$.
Assume that the boundary of each component of $E$ contains a nonempty relatively open subset of $\partial D$.
On $\Omega$ let $A_1,A_2$ have the form realizations of Propositions~\ref{prop:degenerate-second-variation} and~\ref{prop:singular-form-hessian} in the respective ranges of $p$.
Suppose that on $\overline E$ the matrices coincide with a smooth uniformly elliptic matrix $A_E$, and use the corresponding zero-boundary form realizations on $D$.
If $\mathcal Q_1=\mathcal Q_2$ on smooth interface data, then for each $F\in C_c^\infty(E)$ the two source potentials with zero outer trace agree on $E$.
Their Green kernels agree on $E\times E$ as distributions, and their trace forms on $\partial D$ agree.
\end{proposition}
\begin{proof}
Let $X=\{w\in H^1(E):w|_{\partial D}=0\}$ and fix $F\in C_c^\infty(E)$.
For either $j$, consider the functional
\[
 J_j(w)=\frac{1}{2}\int_E A_E\nabla w\cdot\nabla w\,\dd x
       +\frac{1}{2}\mathcal Q_j(w|_\Sigma)-\int_E Fw\,\dd x,\qquad w\in X.
\]
The exterior Poincar\'e inequality and ellipticity give a coercive quadratic part on $X$, so $J_j$ has a unique minimizer.

We show that this minimizer is the exterior restriction of the source potential on $D$, which minimizes one half of the global quadratic energy minus the source pairing.
For $p>2$, let smooth zero-boundary functions approximate a given global energy vector in the weighted gradient norm.
Their restrictions converge in $H^1(E)$ to a potential $w\in X$ by the exterior Poincar\'e inequality.
Their interior energies dominate $\mathcal Q_j$ of their interface traces.
Passing to the limit, using trace continuity, bounds the global functional from below by $J_j(w)$.
Conversely, for smooth $w\in X$, take smooth interior competitors with trace $w|_\Sigma$ and energies tending to $\mathcal Q_j(w|_\Sigma)$.
Gluing each competitor to $w$ gives an $H^1_0(D)$ function whose weighted gradient belongs to the global completion by boundedness of $A_j$ and smooth density.
Smooth functions with zero outer trace are dense in $X$, and $J_j$ is continuous there, so the two infima agree.

For $1<p<2$, restriction of every global competitor gives the same lower bound.
For any $w\in X$, glue it to the interior minimizer with trace $w|_\Sigma$.
The resulting $H^1_0(D)$ function has finite energy and satisfies the zero-gradient constraint on the interior critical set, since $A_E$ is uniformly elliptic throughout $E$.
This proves equality of the infima also in this range.
In both cases the global minimizer therefore restricts to the unique minimizer of $J_j$.
The two trace forms agree on $H^{1/2}(\Sigma)$ by continuity, hence $J_1=J_2$.
Varying $F$ identifies the kernels of the restricted source operators.
For a prescribed smooth outer trace, translate $X$ by a common lifting supported near $\partial D$.
The same minimization with $F=0$ gives equality of the two outer trace minima.
\end{proof}

Exterior kernels can also be compared from the outer trace forms in either range of $p$.
Suppose the outer forms agree and the tensors coincide on a connected noncritical open set $O$ containing an inner collar of an open patch $\Gamma\subset\partial D$.
For each smooth outer trace $h$, the two form potentials $v_{j,h}$ have equal Dirichlet and conormal data on $\Gamma$, so boundary and interior unique continuation give $v_{1,h}=v_{2,h}$ in $O$~\cite[Chapter~3]{Isakov}.
For $F\in C_c^\infty(O)$, let $w_j$ be the source potentials with zero outer trace.
Testing the source equation with the zero-trace part of $v_{j,h}$ and using the form equation for $v_{j,h}$ gives
\[
\int_\Gamma h\,A_j\nabla w_j\cdot\nu\,\mathrm dS=-\int_O Fv_{j,h}\,\dd x,
\qquad h\in C_c^\infty(\Gamma).
\]
The equality of the right-hand sides gives zero Cauchy data for $w_1-w_2$ on $\Gamma$. This difference solves the common homogeneous equation in $O$, so unique continuation gives $w_1=w_2$ there. Varying $F$ identifies the two kernels on $O\times O$.

By Lemma~\ref{qr:lem:jets}, extend $\gamma_1,u_1$ smoothly a short distance outside $\Omega$, retaining positivity and $|\nabla U_1|>0$.
Let $D$ be a sufficiently small smooth outward thickening.
Every component of $E=D\setminus\overline\Omega$ is a collar meeting $\partial D$.
Set
\begin{equation}\label{qr:eq:exterior-background-match}
(\gamma_2,U_2)=(\gamma_1,U_1)\quad\text{on }E,
\end{equation}
and retain the original pair inside $\Omega$.
Equality of all jets makes these pastings smooth near the interface.
The comparison solution may remain only $C^{1,\alpha}$ in the interior critical region.
On the noncritical set of each $U_j$, set $A_j=\gamma_jDJ(\nabla U_j)$. At critical points use the zero extension for $p>2$ and the zero-gradient constraint on the form domain for $1<p<2$.
Then $A_1$ is smooth and uniformly elliptic on $D$, and the two matrices agree and are uniformly elliptic on all exterior collars.

The exterior extensions satisfy a common linear source equation.
The flux $A_j\nabla U_j$ on the noncritical set equals $(p-1)\gamma_jJ(\nabla U_j)$ and is interpreted as zero on the critical set. This gives
\begin{equation}\label{qr:eq:common-source}
-\diver(A_j\nabla U_j)=H,
\qquad H=0\text{ in }\Omega,
\end{equation}
with the same smooth $H$ on $D$.
It is flat at $\partial\Omega$, although its support may accumulate there.
Interface flux matching ensures that no surface distribution occurs.

The same source identity extends to the global energy realizations.
Choose a common smooth outer trace extension $\eta$ supported in an exterior collar.
For $p>2$, the weighted gradient of $U_j-\eta$ belongs to $\mathcal H_{A_j}^0$ by boundedness of $A_j$ and ordinary $H^1_0$ density.
The source functional is bounded in energy norm.
Indeed $H$ vanishes in $\Omega$, and boundary Poincar\'e on the exterior collars, where $A_j$ is uniformly positive, gives for $v\in C_c^\infty(D)$
\[
\left|\int_D Hv\dd x\right|=\left|\int_E Hv\dd x\right|
\le C\|H\|_{L^2(E)}\|A_j^{1/2}\nabla v\|_{L^2(D)}.
\]
The identity on $C_c^\infty(D)$ thus extends to the energy completion.
For $1<p<2$, the difference belongs to $\mathcal V_0$: its gradient vanishes on the critical set, since $\eta$ is supported in the exterior, and
\[
a(U_j-\eta,U_j-\eta)
\le2(p-1)\int_D\gamma_j|\nabla U_j|^p\dd x+2a(\eta,\eta)<\infty.
\]
Here $a(U_j,U_j)=(p-1)\int_D\gamma_j|\nabla U_j|^p\dd x$.
The original weak equation and \eqref{qr:eq:common-source} can be tested against $H^1_0(D)\subset W^{1,p}_0(D)$, which contains $\mathcal V_0$.

\begin{lemma}
\label{qr:lem:gauge}
Let $x_0\in\overline\Omega$, and suppose the backgrounds $U_j$ are noncritical near $x_0$ and satisfy \eqref{qr:eq:common-source} with the same smooth source $H$, where $H=0$ in $\Omega$.
Suppose a local diffeomorphism $F$ carries $A_1$ to $A_2$ and is the identity on a known open side $W$, with $x_0\in\partial W$, on which $U_1=U_2$.
At a point of $\partial\Omega$, take $W$ to be its exterior collar side.
Then $F=\operatorname{Id}$ and $\gamma_1=\gamma_2$ near $x_0$.
\end{lemma}
\begin{proof}
The conductivity change of variables gives
\[
-\diver\bigl(A_1\nabla(U_2\circ F)\bigr)
=|\det DF|H\circ F.
\]
At an interior point, restrict to a neighbourhood contained in $\Omega$ whose image is also contained in $\Omega$; both source terms then vanish.
At a boundary point $F$ fixes the exterior side and, by smoothness, fixes the interface and has derivative $I$ there.
In boundary coordinates its normal component has the form $F_n(x)=x_n a(x)$ with $a>0$ after restriction, so it preserves both sides.
The pulled-back source is $|\det DF|H\circ F$.
It equals $H$: on the exterior $F$ is the identity, and on the interior both sources are zero.
Thus in both cases $U_2\circ F-U_1$ solves a homogeneous smooth elliptic equation.
It vanishes on $W$ because $F=\operatorname{Id}$ and $U_1=U_2$ there.
Unique continuation gives $U_2\circ F=U_1$ nearby.

We use the constitutive rigidity argument of Lin and Lin~\cite[Proposition~3.2]{LL}, which extends the planar argument in~\cite[Section~3]{CF}.
Let $e$ denote the Euclidean metric and suppress the subscript $j$.
Put $\sigma=\gamma|\dd U|_e^{p-2}$, $g=(\det A)^{1/(n-2)}A^{-1}$ in Cartesian coordinates, and $c=(p-1)^{1/(n-2)}\sigma^{2/(n-2)}$.
The eigenvalues of $A$ in the gradient direction and on its orthogonal complement are $(p-1)\sigma$ and $\sigma$, respectively. Hence
\[
g=c\left(e-\frac{p-2}{p-1}\frac{\dd U\otimes\dd U}{|\dd U|_e^2}\right),
\qquad |\dd U|_g^2=\frac{p-1}{c}|\dd U|_e^2.
\]
Eliminating $|\dd U|_e$ gives the tensor identity
\begin{equation}\label{qr:eq:constitutive-conformal}
g+(p-2)\frac{\dd U\otimes\dd U}{|\dd U|_g^2}=c\,e.
\end{equation}
The conductivity transformation law gives $F^*g_2=g_1$, and the background correspondence gives $F^*\dd U_2=\dd U_1$.
Pulling back \eqref{qr:eq:constitutive-conformal} therefore yields $F^*(c_2 e)=c_1 e$.
Since $n\ge3$, Liouville's theorem~\cite{KM} identifies $F$ on a connected neighbourhood of $x_0$ with the restriction of a M\"obius transformation.
It agrees with the identity on an open subset and hence throughout that neighbourhood.
Consequently $c_1=c_2$ and $\dd U_1=\dd U_2\ne0$, which gives $\gamma_1=\gamma_2$.
\end{proof}

We now prove Theorem~\ref{qr:thm:single}.

\begin{proof}
The enlarged-domain forms have symmetric source Green kernels on each noncritical component meeting an outer collar.
For $p>2$ this follows by Riesz representation of compactly supported sources using the anchored local Poincar\'e estimate. For $p<2$ it follows from the coercive form on $\mathcal V_0$.
Both kernels solve the local fundamental equations in each variable.
Subtracting the ordinary Dirichlet Green kernel of a small noncritical ball leaves a distribution harmonic in both variables, including the diagonal.
Elliptic regularity for the sum of the two local operators makes this remainder jointly smooth.
The physical second responses identify the two interior trace forms by Propositions~\ref{prop:degenerate-second-variation} and~\ref{prop:singular-form-hessian}.
Proposition~\ref{qr:prop:glue} therefore gives $G_1=G_2$ on $E_k\times E_k$ for every exterior collar component $E_k$.
These are the local kernel hypotheses of Theorem~\ref{le:thm:extension}.

At every $x_0\in\partial\Omega$, both backgrounds are noncritical.
Choose a small source ball $S$ in the known exterior side, away from $x_0$, and use the paired functions $y\mapsto G_j(s,y)$ for $s\in S$.
They realize all admissible first and second harmonic jets locally, by Lemma~\ref{le:lem:green-jets}.
Select finitely many paired kernel functions to give harmonic coordinate maps $X_j$ and a spanning family of first-side coordinate Hessians.
Every pair agrees on the exterior known side, and all source points are fixed before the local shrinking argument.
Set $g_j=(\det A_j)^{1/(n-2)}A_j^{-1}$. The identity $\sqrt{\det g_j}\,g_j^{-1}=A_j$ makes the weak metric-volume point source agree with the unit point source for the conductivity operator.
In the paired harmonic coordinates $X_j$ centred at $x_0$, apply Theorem~\ref{le:thm:extension} to $(X_j^{-1})^*g_j$ and the kernels $G_j(X_j^{-1}(x),X_j^{-1}(y))$.
The resulting map $F=X_2^{-1}\circ X_1$ is the identity on the exterior side and carries $A_1$ to $A_2$.
The backgrounds agree on that side by \eqref{qr:eq:exterior-background-match} and satisfy the common-source identity \eqref{qr:eq:common-source}.
Lemma~\ref{qr:lem:gauge} therefore applies and gives equality of the scalar weights across $x_0$.
Compactness therefore provides a full interior boundary collar on which the coefficients and backgrounds agree.

Choose one exterior collar and let $C$ be its connected noncritical component for the comparison background.
Let $\mathcal O$ be the connected component, containing the adjacent recovered interior collar, of
\[
\operatorname{int}_{C\cap\Omega}\{A_1=A_2\}.
\]
The backgrounds solve the same homogeneous linear equation on $\mathcal O$ and agree on its initial collar, so ordinary unique continuation gives
\begin{equation}\label{qr:eq:known-background-match}
U_1=U_2\quad\text{on }\mathcal O.
\end{equation}
On the connected open set joining the chosen exterior collar to $\mathcal O$ through the recovered interface neighbourhood, the kernels agree by unique continuation in each variable in turn, starting from the exterior kernel identity. Their identical pole terms cancel in the difference.
The background and tensor identities also give $\gamma_1=\gamma_2$ on $\mathcal O$.

If $\mathcal O\ne\Omega$, a path in connected $\Omega$ gives an interior exit, and a largest ball with centre sufficiently near that exit gives a ball in $\mathcal O$ with closure in $\Omega$ tangent to its frontier at $x_0$.
Continuity gives $\nabla U_2(x_0)=\nabla U_1(x_0)\ne0$.
Thus $x_0$ lies in the same accessible component $C$: a small noncritical ball around it meets $\mathcal O$.
In particular the frontier cannot disappear into the critical set.
Both linearized metrics are smooth near $x_0$. Their local kernels are smooth off the diagonal and have the usual Green singularity on it.
Repeat the paired harmonic coordinate and Hessian construction and apply the local extension theorem.
The resulting $F$ is the identity on the known ball side, where \eqref{qr:eq:known-background-match} gives $U_1=U_2$.
Both backgrounds satisfy \eqref{qr:eq:common-source}, and $H=0$ on a full neighbourhood.
The interior case of Lemma~\ref{qr:lem:gauge} gives $F=\operatorname{Id}$, equality of the backgrounds, and $A_1=A_2$ across the frontier.
This contradicts its definition.
Therefore $\mathcal O=\Omega$ and $\gamma_1=\gamma_2$ throughout the original domain.
\end{proof}

We now prove Theorem~\ref{thm:full}.

\begin{proof}
Choose a globally noncritical solution for $\gamma_1$ by Proposition~\ref{thm:noncritical}, and let $f$ be its boundary value.
Equality of the full nonlinear maps gives equality of the energies and their first variations.
The reference energy has its usual quadratic second response at $f$.
Every limit in \eqref{qr:eq:quadratic-response} for $\gamma_2$ therefore exists and equals the corresponding limit for $\gamma_1$.
Theorem~\ref{qr:thm:single} gives $\gamma_1=\gamma_2$.
\end{proof}

\begin{corollary}
\label{cor:general-reference-local}
Let $n\ge3$, $1<p<\infty$, $p\ne2$, and let $\gamma_0$ be any smooth positive reference coefficient.
Fix $k\ge2$ and $0<\alpha<1$.
There exist $f_0\in C^\infty(\partial\Omega)$ and $\epsilon>0$ such that for any smooth positive coefficients $\gamma_1,\gamma_2$ satisfying
\[
\|\gamma_j-\gamma_0\|_{C^{k,\alpha}(\overline\Omega)}<\epsilon,
\qquad j=1,2,
\]
one has
\[
D_f\Lambda_{\gamma_1}^p(f_0)=D_f\Lambda_{\gamma_2}^p(f_0)
\quad\Longrightarrow\quad \gamma_1=\gamma_2.
\]
The input $f_0$ and the neighbourhood are fixed before the two coefficients are chosen.
Equality means equality of the complete linear boundary operators on smooth perturbations.
\end{corollary}

\begin{proof}
Choose $f_0$ as the trace of the noncritical solution for $\gamma_0$ in Proposition~\ref{thm:noncritical}. The Dirichlet linearization at this solution is invertible on the zero-trace $C^{2,\alpha}$ space. The implicit function theorem therefore gives a fixed coefficient neighbourhood in which the solution with trace $f_0$ stays noncritical on $\overline\Omega$. With smooth coefficients, nondegenerate elliptic regularity makes these solutions smooth up to the boundary.

For the two coefficients in this neighbourhood, let $A_j$ be the tensors in \eqref{eq:linearized-tensor} and set $g_j=(\det A_j)^{1/(n-2)}A_j^{-1}$. The derivative $D_f\Lambda_{\gamma_j}^p(f_0)$ represents the bilinear Dirichlet energy for $A_j$. Since $(\det g_j)^{1/2}g_j^{-1}=A_j$, equality of these derivatives gives equality of the metric Dirichlet energies on all smooth boundary data. By Corollary~1.2 of~\cite{OAILocal}, there is a smooth diffeomorphism $F$ of $\overline\Omega$ fixing $\partial\Omega$ with $g_1=F^*g_2$. Thus $F_*A_1=A_2$. The backgrounds share the trace $f_0$ and are noncritical on the closure, so Proposition~3.2 of Lin and Lin~\cite{LL} gives $\gamma_1=\gamma_2$.
\end{proof}

\section*{Declaration of AI Use}

The authors used ChatGPT (OpenAI, GPT-6 Astra) for mathematical discussions, assistance with mathematical derivations, and improvement of the presentation. The authors reviewed and verified all mathematical arguments and take full responsibility for the content of the manuscript.

\section*{Acknowledgements}

X. Xu is partially supported by the National Key Research and Development Program of China (No. 2024YFA1012303), Fundamental and Interdisciplinary Disciplines Breakthrough Plan of the Ministry of Education of China (JYB2025XDXM805), National Natural Science Foundation of China (No. 12525112), and Zhejiang Key Laboratory of Airspace Awareness and Autonomous Unmanned Systems.
Y. Zhao is supported by National Natural Science Foundation of China (No. 12371421).  T. Zhou is partially supported by the National Key Research and Development Program of China (No. 2024YFA1012301), the Zhejiang Provincial Basic Public Welfare Research Program [%Youth Original Project, 
Grant Number LDQ24A010001], and NSFC Grant 12371426.

\section*{Conflict of Interest Statement}

The authors declare that they have no conflict of interest.

\section*{Data Availability Statement}

Data sharing is not applicable to this article as no datasets were generated
or analyzed during the current study.


\begin{thebibliography}{99}

\bibitem{AIM}
K.~Astala, T.~Iwaniec, and G.~Martin, \emph{Elliptic Partial Differential Equations and Quasiconformal Mappings in the Plane}, Princeton Mathematical Series, vol.~48, Princeton University Press, Princeton, NJ, 2009. \href{https://doi.org/10.1515/9781400830114}{doi:10.1515/9781400830114}.

\bibitem{AP}
K.~Astala and L.~P\"aiv\"arinta, \emph{Calder\'on's inverse conductivity problem in the plane}, Ann. of Math. (2) \textbf{163} (2006), no.~1, 265--299. \href{https://doi.org/10.4007/annals.2006.163.265}{doi:10.4007/annals.2006.163.265}.

\bibitem{BE}
F.~Bozorgnia and O.~Eshkobilov,
\emph{Inverse Robin Spectral Problem for the $p$-Laplace Operator},
preprint (2026).
\href{https://arxiv.org/abs/2603.07613}{arXiv:2603.07613}.

\bibitem{Brander}
T.~Brander, \emph{Calder\'on problem for the $p$-Laplacian: first order derivative of conductivity on the boundary}, Proc. Amer. Math. Soc. \textbf{144} (2016), no.~1, 177--189. \href{https://doi.org/10.1090/proc/12681}{doi:10.1090/proc/12681}.

\bibitem{BHKS}
T.~Brander, B.~Harrach, M.~Kar, and M.~Salo,
\emph{Monotonicity and enclosure methods for the $p$-Laplace equation},
SIAM J. Appl. Math. \textbf{78} (2018), no.~2, 742--758.
\href{https://doi.org/10.1137/17M1128599}{doi:10.1137/17M1128599}.

\bibitem{BKS}
T.~Brander, M.~Kar, and M.~Salo,
\emph{Enclosure method for the $p$-Laplace equation},
Inverse Problems \textbf{31} (2015), no.~4, 045001.
\href{https://doi.org/10.1088/0266-5611/31/4/045001}{doi:10.1088/0266-5611/31/4/045001}.

\bibitem{Calderon}
A.~P.~Calder\'on, \emph{On an inverse boundary value problem}, in Seminar on Numerical Analysis and its Applications to Continuum Physics (Rio de Janeiro, 1980), Soc. Brasil. Mat., Rio de Janeiro, 1980, 65--73. Reprinted in Comput. Appl. Math. \textbf{25} (2006), no.~2--3, 133--138. \href{https://doi.org/10.1590/S0101-82052006000200002}{doi:10.1590/S0101-82052006000200002}.

\bibitem{CaroRogers}
P.~Caro and K.~M.~Rogers, \emph{Global uniqueness for the Calder\'on problem with Lipschitz conductivities}, Forum Math. Pi \textbf{4} (2016), e2, 28~pp. \href{https://doi.org/10.1017/fmp.2015.9}{doi:10.1017/fmp.2015.9}.

\bibitem{CFAniso}
C.~I.~C\^arstea and A.~Feizmohammadi, \emph{An inverse boundary value problem for certain anisotropic quasilinear elliptic equations}, J. Differential Equations \textbf{284} (2021), 318--349. \href{https://doi.org/10.1016/j.jde.2021.02.044}{doi:10.1016/j.jde.2021.02.044}.

\bibitem{CF}
C.~I.~C\^arstea and A.~Feizmohammadi, \emph{Two uniqueness results in the inverse boundary value problem for the weighted $p$-Laplace equation}, Forum Math. Sigma \textbf{13} (2025), e147, 1--14. \href{https://doi.org/10.1017/fms.2025.10095}{doi:10.1017/fms.2025.10095}.

\bibitem{CFKKU}
C.~I.~C\^arstea, A.~Feizmohammadi, Y.~Kian, K.~Krupchyk, and G.~Uhlmann, \emph{The Calder\'on inverse problem for isotropic quasilinear conductivities}, Adv. Math. \textbf{391} (2021), 107956. \href{https://doi.org/10.1016/j.aim.2021.107956}{doi:10.1016/\allowbreak j.aim.2021.107956}.

\bibitem{CG}
C.~I.~C\^arstea and T.~Ghosh,
\emph{Inverse boundary value problems for certain doubly nonlinear parabolic and elliptic equations},
preprint (2026).
\href{https://arxiv.org/abs/2603.08297}{arXiv:2603.08297}.

\bibitem{CK}
C.~I.~C\^arstea and M.~Kar,
\emph{Recovery of coefficients for a weighted $p$-Laplacian perturbed by a linear second order term},
Inverse Problems \textbf{37} (2021), no.~1, 015013.
\href{https://doi.org/10.1088/1361-6420/abcea1}{doi:10.1088/1361-6420/abcea1}.

\bibitem{Colbrook}
M.~J.~Colbrook, \emph{Global uniqueness for the weighted $p$-Calder\'on problem},
preprint (2026).
\href{https://doi.org/10.5281/zenodo.24017133}{doi:10.5281/zenodo.24017133}.

\bibitem{CZ}
C.~I.~C\^arstea and P.~Zimmermann,
\emph{Reconstruction of coefficients in the double phase problem},
preprint (2025).
\href{https://arxiv.org/abs/2504.01691}{arXiv:2504.01691}.

\bibitem{FSU}
J.~Feldman, M.~Salo, and G.~Uhlmann, \emph{The Calder\'on Problem: An Introduction}, Graduate Studies in Mathematics, vol.~253, American Mathematical Society, Providence, RI, 2025. \href{https://doi.org/10.1090/gsm/253}{doi:10.1090/gsm/253}.

\bibitem{GT}
D.~Gilbarg and N.~S.~Trudinger, \emph{Elliptic Partial Differential Equations of Second Order}, second edition, Classics in Mathematics, Springer, Berlin, 2001. \href{https://doi.org/10.1007/978-3-642-61798-0}{doi:10.1007/978-3-642-61798-0}.

\bibitem{GKS}
C.-Y.~Guo, M.~Kar, and M.~Salo, \emph{Inverse problems for $p$-Laplace type equations under monotonicity assumptions}, Rend. Istit. Mat. Univ. Trieste \textbf{48} (2016), 79--99. \href{https://doi.org/10.13137/2464-8728/13152}{doi:10.13137/2464-8728/13152}.

\bibitem{Haberman}
B.~Haberman, \emph{Uniqueness in Calder\'on's problem for conductivities with unbounded gradient}, Comm. Math. Phys. \textbf{340} (2015), 639--659. \href{https://doi.org/10.1007/s00220-015-2460-3}{doi:10.1007/s00220-015-2460-3}.

\bibitem{HormanderI}
L.~H\"ormander, \emph{The Analysis of Linear Partial Differential Operators I: Distribution Theory and Fourier Analysis}, second edition, Classics in Mathematics, Springer, Berlin, 2003. \href{https://doi.org/10.1007/978-3-642-61497-2}{doi:10.1007/978-3-642-61497-2}.

\bibitem{HormanderIII}
L.~H\"ormander, \emph{The Analysis of Linear Partial Differential Operators III: Pseudo-Differential Operators}, Classics in Mathematics, Springer, Berlin, 2007. \href{https://doi.org/10.1007/978-3-540-49938-1}{doi:10.1007/978-3-540-49938-1}.

\bibitem{Isakov}
V.~Isakov, \emph{Inverse Problems for Partial Differential Equations}, third edition, Applied Mathematical Sciences, vol.~127, Springer, Cham, 2017. \href{https://doi.org/10.1007/978-3-319-51658-5}{doi:10.1007/978-3-319-51658-5}.

\bibitem{Kato}
T.~Kato, \emph{Perturbation Theory for Linear Operators}, second edition, Classics in Mathematics, Springer, Berlin, 1995. \href{https://doi.org/10.1007/978-3-642-66282-9}{doi:10.1007/978-3-642-66282-9}.

\bibitem{KSU}
C.~E.~Kenig, J.~Sj\"ostrand, and G.~Uhlmann, \emph{The Calder\'on problem with partial data}, Ann. of Math. (2) \textbf{165} (2007), no.~2, 567--591. \href{https://doi.org/10.4007/annals.2007.165.567}{doi:10.4007/annals.2007.165.567}.

\bibitem{KM}
M.~Kushelman and P.~McGrath, \emph{On Liouville's theorem for conformal maps}, Amer. Math. Monthly \textbf{131} (2024), no.~7, 619--623. \href{https://doi.org/10.1080/00029890.2024.2344409}{doi:10.1080/00029890.2024.2344409}.

\bibitem{KV}
R.~V.~Kohn and M.~Vogelius, \emph{Determining conductivity by boundary measurements}, Comm. Pure Appl. Math. \textbf{37} (1984), no.~3, 289--298. \href{https://doi.org/10.1002/cpa.3160370302}{doi:10.1002/cpa.3160370302}.

\bibitem{LLLS}
M.~Lassas, T.~Liimatainen, Y.-H.~Lin, and M.~Salo, \emph{Inverse problems for elliptic equations with power type nonlinearities}, J. Math. Pures Appl. \textbf{145} (2021), 44--82. \href{https://doi.org/10.1016/j.matpur.2020.11.006}{doi:10.1016/j.matpur.2020.11.006}.

\bibitem{LLS}
M.~Lassas, T.~Liimatainen, and M.~Salo, \emph{The Poisson embedding approach to the Calder\'on problem}, Math. Ann. \textbf{377} (2020), 19--67. \href{https://doi.org/10.1007/s00208-019-01818-3}{doi:10.1007/s00208-019-01818-3}.

\bibitem{LU}
J.~M.~Lee and G.~Uhlmann, \emph{Determining anisotropic real-analytic conductivities by boundary measurements}, Comm. Pure Appl. Math. \textbf{42} (1989), no.~8, 1097--1112. \href{https://doi.org/10.1002/cpa.3160420804}{doi:10.1002/cpa.3160420804}.

\bibitem{Lieberman}
G.~M.~Lieberman, \emph{Boundary regularity for solutions of degenerate elliptic equations}, Nonlinear Anal. \textbf{12} (1988), no.~11, 1203--1219. \href{https://doi.org/10.1016/0362-546X(88)90053-3}{doi:10.1016/0362-546X(88)90053-3}.

\bibitem{LL}
C.-L.~Lin and Y.-H.~Lin, \emph{A rigidity result for the weighted $p$-Laplace equation in higher dimensions}, preprint (2026). \href{https://arxiv.org/abs/2610.05866v1}{arXiv:2610.05866v1}.

\bibitem{Lindqvist}
P.~Lindqvist, \emph{Notes on the $p$-Laplace Equation}, second edition, Report 161, University of Jyv\"askyl\"a, Department of Mathematics and Statistics, 2017. \href{https://jyx.jyu.fi/handle/123456789/54658}{University repository}.

\bibitem{MU}
C.~Mu\~noz and G.~Uhlmann, \emph{The Calder\'on problem for quasilinear elliptic equations}, Ann. Inst. H. Poincar\'e C Anal. Non Lin\'eaire \textbf{37} (2020), 1143--1166. \href{https://doi.org/10.1016/j.anihpc.2020.03.004}{doi:10.1016/j.anihpc.2020.03.004}.

\bibitem{Nachman}
A.~I.~Nachman, \emph{Global uniqueness for a two-dimensional inverse boundary value problem}, Ann. of Math. (2) \textbf{143} (1996), no.~1, 71--96. \href{https://doi.org/10.2307/2118653}{doi:10.2307/2118653}.

\bibitem{OAILocal}
OpenAI, \emph{Smooth anisotropic uniqueness in the Calder\'on problem from one boundary patch}, OpenAI Math Release preprint, September~24, 2026. \href{https://github.com/openai/math/blob/4eaee87548250b2682affda7d05d947c05554bae/preprints/Smooth-Anisotropic-Uniqueness-in-the-Calderon-Problem-from-One-Boundary-Patch-September-24-2026/paper.pdf}{Preprint and source repository}.

\bibitem{PMT}
G.~Piscitelli, V.~Mottola, and A.~Tamburrino,
\emph{Monotonicity Principle and ``$p$-Laplace Signature'' for Tomography in Nonlinear Elliptic Inverse Problems},
preprint (2026).
\href{https://arxiv.org/abs/2608.23085}{arXiv:2608.23085}.

\bibitem{SZ}
M.~Salo and X.~Zhong, \emph{An inverse problem for the $p$-Laplacian: boundary determination}, SIAM J. Math. Anal. \textbf{44} (2012), no.~4, 2474--2495. \href{https://doi.org/10.1137/110838224}{doi:10.1137/110838224}.

\bibitem{SU}
J.~Sylvester and G.~Uhlmann, \emph{A global uniqueness theorem for an inverse boundary value problem}, Ann. of Math. (2) \textbf{125} (1987), no.~1, 153--169. \href{https://doi.org/10.2307/1971291}{doi:10.2307/1971291}.

\bibitem{Taylor}
M.~E.~Taylor, \emph{Partial Differential Equations III: Nonlinear Equations}, second edition, Applied Mathematical Sciences, vol.~117, Springer, New York, 2011. \href{https://doi.org/10.1007/978-1-4419-7049-7}{doi:10.1007/978-1-4419-7049-7}.

\bibitem{Wolff}
T.~H.~Wolff, \emph{Gap series constructions for the $p$-Laplacian}, J. Anal. Math. \textbf{102} (2007), 371--394. \href{https://doi.org/10.1007/s11854-007-0026-9}{doi:10.1007/s11854-007-0026-9}.

\bibitem{WZ}
R.~Wu and T.~Zhou, \emph{Partial data Calder\'on problem for quasilinear conductivities in dimension 2}, preprint (2026). \href{https://arxiv.org/abs/2607.17126v1}{arXiv:2607.17126v1}.

\end{thebibliography}
\end{document}